\documentclass[12pt,a4paper]{article}

\usepackage[english]{babel}
\usepackage[T1]{fontenc}

\usepackage{bm}
\usepackage{lmodern}
\usepackage[normalem]{ulem}

\usepackage[top=2.25cm, bottom=2.75cm, left=2.75cm, right=2.75cm]{geometry}
\usepackage{latexsym}
\usepackage{pdflscape}
\usepackage{fancyhdr}
\usepackage{setspace}

\usepackage{graphicx}
\usepackage[dvipsnames]{xcolor}
\newif\ifrevhighlight
\revhighlighttrue
\definecolor{revcolor}{RGB}{190,30,45}

\usepackage{epstopdf}
\usepackage{epsf}
\usepackage{eepic}
\usepackage{tikz}
\usetikzlibrary{shadings,shapes,arrows,calc,positioning,shadings,decorations.markings, patterns}

\definecolor{jkuGreen}{RGB}{76,172,78}
\definecolor{jkuLightgreen}{RGB}{187,208,50}
\definecolor{jkuGrey}{RGB}{128,130,136}
\definecolor{jkuBlue}{RGB}{4,110,152}
\definecolor{jkuYellow}{RGB}{251,186,0}
\definecolor{jkuRed}{RGB}{231,55,41}
\definecolor{jkuPurple}{RGB}{156,71,123}
\definecolor{fgd}{RGB}{30,30,30}

\tikzset{
  axisline/.style={->,>=stealth,fgd},
  im/.style={fill=jkuBlue,draw=jkuBlue,rectangle,minimum size=3pt,inner sep=0pt},
  ub/.style={fill=jkuRed,draw=jkuRed,rectangle,minimum size=3pt,inner sep=0pt},
  lb/.style={fill=jkuPurple,draw=jkuPurple,circle,minimum size=3pt,inner sep=0pt},
  lower/.style={fill=jkuPurple,draw=jkuPurple},
  midline/.style={line width=2pt},
  zone/.style={fill=jkuGrey,fill opacity=0.25},
}

\usepackage[numbers]{natbib}

\usepackage{amsmath,amssymb,amsfonts,amscd}

\usepackage{array}
\usepackage{booktabs}
\usepackage{colortbl}
\newcommand{\convsep}{\arrayrulecolor{black!20}\midrule[0.3pt]\arrayrulecolor{black}}
\usepackage{enumitem}
\usepackage{caption}
\usepackage[format=hang,margin=10pt]{subcaption}
\usepackage{listings}
\usepackage{varwidth}

\usepackage{algorithm}
\usepackage{algpseudocode}
\usepackage[numbered,framed]{matlab-prettifier}
\usepackage{amsthm}
\usepackage[linguistics]{forest}
\forestset{
nice empty nodes/.style={
    for tree={l sep*=2},
    delay={where content={}{shape=coordinate}{}}
},
}

\usepackage{changepage}
\usepackage{xifthen}
\usepackage{aliascnt}

\usepackage{placeins}
\usepackage{hyperref}
\usepackage[nameinlink,noabbrev]{cleveref}

\numberwithin{equation}{section}
\setlist[itemize,1]{label=$\bullet$}
\setlist[itemize,2]{label=$\triangleleft$}
\setlist[enumerate,1]{label=(\roman*)}
\setlist[enumerate,2]{label=(\encrabic*)}

\hypersetup{
    breaklinks=true,
    unicode=true,
    pdfpagelayout=OneColumn,
    bookmarksnumbered=true,
    bookmarksopen=true,
    bookmarksopenlevel=0,
    pdfborder={0 0 0},
    colorlinks=true,
    linkcolor=Cerulean,
    citecolor=Cerulean,
}

\algnewcommand\enclgorithmicinput{\textbf{Input:}}
\algnewcommand\enclgInput{\item[\enclgorithmicinput]}
\algnewcommand\enclgorithmicoutput{\textbf{Output:}}
\algnewcommand\enclgOutput{\item[\enclgorithmicoutput]}

\lstMakeShortInline"
\newtheoremstyle{dotless}{}{}{\itshape}{}{\bfseries}{}{ }{}
\newtheoremstyle{no-italic}{}{}{}{}{\bfseries}{}{ }{}
\theoremstyle{dotless}
\newtheorem{theorem}{Theorem}[section]
\newaliascnt{lemma}{theorem}
\newtheorem{lemma}[lemma]{Lemma}
\aliascntresetthe{lemma}
\newaliascnt{corollary}{theorem}
\newtheorem{corollary}[corollary]{Corollary}
\aliascntresetthe{corollary}
\newaliascnt{proposition}{theorem}

\aliascntresetthe{proposition}
\newaliascnt{definition}{theorem}
\newtheorem{definition}[definition]{Definition}
\aliascntresetthe{definition}
\newaliascnt{remark}{theorem}

\aliascntresetthe{remark}
\newaliascnt{assumption}{theorem}
\newtheorem{assumption}[assumption]{Assumption}
\aliascntresetthe{assumption}
\newaliascnt{example}{theorem}
\newtheorem{example}[example]{Example}
\aliascntresetthe{example}
\theoremstyle{no-italic}

\newcommand*{\R}{\mathbb{R}}

\newcommand*{\N}{\mathbb{N}}

\newcommand{\norm}[1]{\left\lVert #1 \right\rVert}
\newcommand{\encbs}[1]{\left\lvert #1 \right\rvert}

\DeclareMathOperator{\cl}{cl}
\DeclareMathOperator{\inner}{int}
\DeclareMathOperator{\diag}{diag}

\DeclareMathOperator{\vol}{vol}
\DeclareMathOperator{\conv}{conv}

\newcommand{\set}[2]{\left\lbrace #1 \;\middle|\; #2 \right\rbrace}
\newcommand{\eff}{\mathcal{E}}
\newcommand{\nd}{\mathcal{N}}
\newcommand{\A}{\mathcal{A}}
\newcommand{\enc}{E}
\newcommand{\uref}{U_{\mathrm{ref}}}
\newcommand{\ball}{\mathbb{B}}

\newcommand{\vfun}[3]{#1 \colon \R^{#2} \to \R^{#3}}

\newcommand{\sfun}[2]{#1 \colon \R^{#2} \to \R}

\newcommand{\st}{\quad\mbox{s.t.}\quad}

\title{A common quality theory for approximations of the nondominated set in multi-objective optimization}
\author{Leo Warnow\thanks{Institute of Production and Logistics Management, Johannes Kepler University Linz, Altenberger Str. 69, 4040 Linz, Austria,
{\texttt{leo.warnow@jku.at}}}}
\date{December 20, 2026}

\begin{document}

\maketitle

\begin{abstract}
    Approximations of the nondominated set of a multi-objective optimization problem are reported in several formats.
    These include finite sets of attainable points, enclosures, polyhedral sandwiches, and open node lists of branch-and-bound methods.
    In general, each of these formats carries its own quality measures.
    We show that all of them present one object, namely a pair consisting of a region of the criterion space that has been excluded and a region that is still admitted for the approximation of the nondominated set, and we call such a pair an approximation certificate.
    The dominance-based quality measures of most approximation methods are functionals of that pair, and they are monotone along the order in which one certificate refines another.
    We embed a broad class of these measures from the literature in a common framework with a universal gap-type and volume-type quality measure.
    We convert instances of both measures into each other at explicit constants and we exhibit pairs of measures for which no conversion exists.
\end{abstract}

\noindent {\small\textbf{Key Words:}} multi-objective optimization, quality measure, approximation, enclosure, hypervolume

\vspace{2ex} \noindent {\small\textbf{Mathematics subject classifications (MSC 2020):}} 90C29, 90C59, 65K05


\section{Introduction}
\label{section:introduction}
For a multi-objective optimization problem, the nondominated set can be computed exactly only in special cases, for instance for (mixed-integer) linear problems \citep{Adelgren2022,Benson1998} or for integer problems with finitely many nondominated points.
As soon as continuous variables and nonlinearities are present, the nondominated set (in general) cannot be computed exactly.
Thus, one computes an approximation of it.
While all results in this paper also apply to the special cases of integer and linear optimization problems, its primary focus and intent are to address that nonlinear setting.

Solution algorithms for multi-objective optimization problems report their output in one of several formats.
Representation methods return a finite set of attainable points in the criterion space, and the variety of such methods is large enough to be classified further, see \citep{Faulkenberg2010,Puchinger2005}.
Enclosure methods return a lower and an upper bound set whose induced region contains the nondominated set \citep{Eichfelder2021,Eichfelder2022,Eichfelder2023}.
Polyhedral sandwiching methods return an inner and an outer approximation of the upper image \citep{Benson1998,Bokrantz2013,Doerfler2022,Lammel2025,Loehne2014,Rennen2011}.
Multi-objective branch-and-bound methods hold a list of incumbents together with the bound sets of their open subproblems at every stage \citep{Adelgren2022,Bauss2024,DeSantis2020}.

Each of these formats possesses its own quality measures.
Representations are measured by the (additive or multiplicative) $\varepsilon$-indicator and by the hypervolume indicator \citep{Zitzler1998,Zitzler2003} among many others, see the surveys \citep{Audet2021,Li2019}.
Enclosures are measured by their width \citep{Eichfelder2021}, sandwiches by a directed distance between the two approximation sets \citep{Bokrantz2013,Loehne2014,Rennen2011}, and branch-and-bound methods by Hausdorff-type or hypervolume-type gaps between their bound sets \citep{Adelgren2022,Bauss2024,Ehrgott2007,Forget2024} as well as other volume-type measures \citep{DeSantis2020}.

So far, the various methods and their quality measures have mostly been studied in isolation, and the literature does barely compare or link them.
This is mainly since in their original forms, a quality guarantee stated for one of these methods says little about the others, as their associated quality measures are not functions of the same data.
For instance, the $\varepsilon$-indicator is a function of a finite point set and of the nondominated set, the width is a function of two bound sets, and the sandwich gap is a function of two polyhedra.
What is more, the outputs of these methods and what they claim with regards to the nondominated set differ as well.
A set of attainable points claims that the region it dominates contains no nondominated point, while a lower bound set claims that no attainable point lies below it, and no number of attainable points certifies a nontrivial claim of the second kind.

How a quality measure should behave has a literature of its own on the representation side.
To the best of our knowledge, Hansen and Jaszkiewicz \citep{Hansen1998} were the first to assess quality measures by their consistency with the comparison of approximation sets, and Zitzler et al.\ \citep{Zitzler2003} formalize this as compatibility with and completeness for a dominance relation between such sets.
The surveys of Li and Yao \citep{Li2019} and of Audet et al.\ \citep{Audet2021} record how many measures are in use for the various representation techniques.
What is more, the definition of a representation itself is currently under discussion as indicated by recent contributions like \citep{HumbertRopers2026}.
For the two most used quality indicators, Bringmann and Friedrich \citep{Bringmann2013} determine how well hypervolume-maximal sets of a fixed cardinality approximate the nondominated set in the $\varepsilon$-indicator.
On the coverage side, i.e., for approximation paradigms that compute a superset of the nondominated set, to the best of our knowledge, there is no comparable line of work, and across the representation and coverage paradigms no result converts one quality measure into another in general.

This paper proposes exactly that missing link, i.e., a general framework within which the measures of the above-mentioned methods are captured and can be compared to one another.
Whatever a method reports, its output supports two kinds of claims about the nondominated set.
It claims that a certain region of the criterion space contains no nondominated point, and/or it admits a second region as the one in which nondominated points may still lie.
We call such a pair of regions an approximation certificate, see \Cref{def:approximation certificate}, and \Cref{thm:paradigms} shows that representations with and without an a priori guarantee, enclosures, polyhedral sandwiches, and the open node lists of branch-and-bound methods all present one.
What is more, we derive a general framework for quality measures of approximation certificates, and we show that several quality measures from the literature are special cases of these general definitions.

\pagebreak
Usually, an approximation algorithm is expected to exclude more and admit less of the criterion space with each iteration, and we formalize this expectation in the so-called refinement order of \Cref{def:refinement order}.
The width of a coverage, the volume of a region, the $\varepsilon$-indicator along an arbitrary direction and also hypervolume-based measures are monotone quality measures with respect to that order, see \Cref{thm:monotonicity directed gap,thm:monotonicity volume}.

What is more, when embedded in the framework of approximation certificates, several quality measures from the literature convert into each other, and \Cref{tab:conversion,tab:conversion families} in the appendix collect each of these conversions with its underlying assumptions.
\Cref{tab:non-conversion} summarizes the cases where conversion, in general, cannot be expected.
In particular, we show that the width of a coverage and the $\varepsilon$-indicator of a representation bound each other in both directions and for an arbitrary number of objectives, see \Cref{thm:width bounds epsilon indicator chain}.
Beyond that, every gap-type measure bounds certain volume-type measures up to some constant.
Since these constants depend on the area of interest and are dimensionally inhomogeneous, even in our generalized framework there is a need to leave the two families of gap-type and volume-type measures distinct.
This is underlined by the fact that two coverage regions of the same width can have volumes whose quotient is arbitrarily large, see \Cref{thm:no collapse}, and the enclosure that a representation induces through its local bound sets can have arbitrarily large width even when the representation is exact, see \Cref{ex:associated width bad}.

The remainder of this paper is organized as follows.
In \Cref{section:preliminaries} we recap the most important notations and concepts required throughout this paper.
\Cref{section:certificates} introduces the approximation certificate, shows which existing methods present one, and develops the refinement order together with the monotonicity of the measures along it.
\Cref{section:gap measures} establishes a generalized framework for gap-type quality measures and shows how existing quality measures from the literature fall into this framework and can be compared to one another.
\Cref{section:volume measures} characterizes the second family of volume-type measures and proposes how to compute them without knowledge of the exact nondominated set.
Finally, \Cref{section:gaps to volumes} converts the one family into the other, and \Cref{section:conclusions} concludes the paper.
The appendix collects all conversions in \Cref{tab:conversion,tab:conversion families,tab:non-conversion} and briefly discusses quality measures from the literature that lie outside our framework.

\section{Preliminaries}
\label{section:preliminaries}
For $m \geq 2$ continuous objective functions $\sfun{f_i}{n},\ i \in [m]:=\{1,2,\ldots,m\}$, on a nonempty and compact feasible set $S \subseteq \R^n$, we study the multi-objective optimization problem
\begin{equation}
    \min \limits_{x} \; f(x) \st  x \in S
    \tag{MOP}
    \label{op:MOP}
\end{equation}
with $f = \vfun{(f_1,f_2,\ldots,f_m)}{n}{m}$.
The feasible set $S$ may include integrality constraints, and we assume neither linearity nor convexity of the objective functions.

Throughout, relations between vectors such as $x^1 \leq x^2$ are always meant componentwise, and $e := (1,\ldots,1)^\top$ denotes the all-ones vector.
The criterion space $\R^m$ is ordered by an ordering cone $K \subseteq \R^m$, which we assume throughout to be closed, convex, pointed, and solid.
For $y^1,y^2 \in \R^m$ we write $y^1 \leq_K y^2$ if $y^2 - y^1 \in K$ and $y^1 <_K y^2$ if $y^2 - y^1 \in \inner(K)$.
Further, we denote by $d \in \inner(K)$ a fixed direction.
All gap-type measures of this paper, such as the width of an enclosure and the additive $\varepsilon$-indicator, measure along this direction $d$.
It is often used to account for different tolerances in the case of non-normalized objective functions.
The default case throughout this paper is the natural ordering cone $K = \R^m_+$ together with $d = e$, in which $\leq_K$ and $<_K$ are the componentwise relations $\leq$ and $<$.
We refer to \citep{Jahn2011,Luc2016,Loehne2011,Sawaragi1985} for the theory of vector optimization with respect to such an ordering cone.
For $l,u \in \R^m$ we write
\begin{equation*}
    [l,u] := \set{y \in \R^m}{l \leq_K y \leq_K u} = (\{l\} + K) \cap (\{u\} - K)
\end{equation*}
for the order interval with these bounds and $(l,u) := \set{y \in \R^m}{l <_K y <_K u}$ for its interior.
In the default case these are the closed and the open box with the bounds $l$ and $u$.

In general, the objective functions of \eqref{op:MOP} conflict with each other, so that no feasible point minimizes all of them at the same time.
For this reason, we rely on the optimality concepts of efficiency and nondominance.
We remark that these terms are mostly used for the natural ordering cone and can also be defined for more general cones, see for instance \citep{Sawaragi1985}, and \citep{Jahn2011} uses the more general term of $K$-minimal elements for arbitrary vector optimization problems.
\begin{definition}
    \label{def:efficient}
    A point $\bar{x} \in S$ is called an efficient solution of \eqref{op:MOP} if there exists no $x \in S$ with $f(x) \leq_K f(\bar{x})$ and $f(x) \neq f(\bar{x})$.
    It is called a weakly efficient solution of \eqref{op:MOP} if there exists no $x \in S$ with $f(x) <_K f(\bar{x})$.
\end{definition}
For $K = \R^m_+$ this is the familiar componentwise formulation, in which efficiency of $\bar x$ excludes any $x \in S$ with $f_i(x) \leq f_i(\bar x)$ for all $i \in [m]$ and $f_j(x) < f_j(\bar x)$ for at least one $j \in [m]$, see \citep{Ehrgott2005,Miettinen1998}.
As most of our analysis takes place in the criterion space, we also need the corresponding concept there, namely the concept of nondominated points.
\begin{definition}
    \label{def:nondominated}
    Let $y^1,y^2 \in \R^m$.
    The point $y^2$ is dominated by $y^1$ if $y^1 \neq y^2$ and $y^1 \leq_K y^2$.
    For a set $N \subseteq \R^m$ a point $y \in \R^m$ is dominated given $N$ if there exists $\hat{y} \in N$ such that $\hat{y} \neq y$ and $\hat{y} \leq_K y$.
    If $y$ is not dominated given $N$, it is called nondominated given $N$ and in case $y \in N$ it is called a nondominated point of $N$.

    Analogously, the point $y^2$ is strictly dominated by $y^1$ if $y^1 <_K y^2$ and a point $y \in \R^m$ is strictly dominated given a set $N \subseteq \R^m$ if there exists $\hat{y} \in N$ such that $\hat{y} <_K y$.
    If $y$ is not strictly dominated given $N$, it is called weakly nondominated given $N$ and in case $y \in N$ it is called a weakly nondominated point of $N$.
\end{definition}
We call a set $N \subseteq \R^m$ stable if none of its points is dominated given $N$, that is, if the points of $N$ are mutually incomparable with respect to $\leq_K$.
Since the images $f(\bar{x})$ of efficient solutions $\bar{x} \in S$ of \eqref{op:MOP} are nondominated given $f(S)$, these images are called nondominated points of \eqref{op:MOP}.
The set of efficient solutions of \eqref{op:MOP}, also called the efficient set, is denoted by $\eff \subseteq \R^n$, and the set of nondominated points, also called the nondominated set, by $\nd \subseteq \R^m$, i.e.,\ $\nd := \set{f(x) \in \R^m}{x \in \eff}$.
Under our standing assumptions on \eqref{op:MOP}, the nondominated set is externally stable, and we record this property here, since we rely on it throughout the paper.
\begin{lemma}
    \label{lem:external stability}
    Let the objective functions of \eqref{op:MOP} be continuous and let $S$ be nonempty and compact.
    Then it holds that $f(S) + K = \nd + K$.
    Equivalently, for every $y \in f(S)$ there exists $\bar y \in \nd$ with $\bar y \leq_K y$.
\end{lemma}
This external stability property is well-known from the literature, see for instance \citep[Theorem~3.2.9]{Sawaragi1985}, which states it for an arbitrary closed, convex, pointed ordering cone.
We write $\mathcal{P} := f(S) + K$ for the upper image of \eqref{op:MOP}, so that \Cref{lem:external stability} reads $\mathcal{P} = \nd + K$.

Furthermore, we call a set $A \subseteq \R^m$ an upper set if $A + K \subseteq A$, and a lower set if $A - K \subseteq A$.
Thus $M + K$ is an upper set and $M^\prime - K$ is a lower set for arbitrary $M, M^\prime \subseteq \R^m$, and the upper image $\mathcal{P}$ is an upper set.
A set is a lower set if and only if its complement is an upper set.

Beyond that, $\Lambda$ denotes the Lebesgue measure on $\R^m$.
All sets whose Lebesgue measure is taken in this paper arise from closed sets, upper sets and lower sets by finitely many unions, intersections and differences, or differ from such sets only on a Lebesgue null set.
These are all measurable, since every upper set and every lower set differs from its interior by a subset of a Lebesgue null set by \Cref{lem:null boundary} and the Lebesgue measure is complete, and we use this fact without further mention.
We also use repeatedly that for nonempty and compact sets $M,M^\prime \subseteq \R^m$ the sets $M + K$ and $M^\prime - K$ are closed and
\begin{equation}
    \label{eq:compact intersection}
    (M + K) \cap (M^\prime - K) \text{ is compact, and hence of finite Lebesgue measure.}
\end{equation}

The focus of this paper is on approximations of the nondominated set of \eqref{op:MOP}.
To the best of our knowledge, there is no standard definition in the literature of what an approximation actually is, other than some set $\A \subseteq \R^m$.
However, the two most common subclasses of approximations are representations and coverages.
Representations are finite sets of attainable points in the criterion space, i.e., $\A \subseteq f(S)$, which is sometimes relaxed to $\A \subseteq \mathcal{P}$.
Usually, representation approaches aim for not only attainable, but actually (weakly) nondominated points.
One concept that is widely used and closely related to this idea is the $\varepsilon$-approximation of the nondominated set.
\begin{definition}
    \label{def:epsilon approximation}
    A set $\A \subseteq \R^m$ is called $\varepsilon$-approximation of the nondominated set $\nd$ of \eqref{op:MOP} for some $\varepsilon \in \R$ if $\nd \subseteq (\A - \varepsilon d) + K$.
\end{definition}
The tolerance is thus measured along the fixed direction $d$, and in the default case $K = \R^m_+$ with $d = e$ the condition reads $\nd \subseteq (\A - \varepsilon e) + \R^m_+$, which is most common.
In addition to this additive variant of an $\varepsilon$-approximation, there exists also a multiplicative variant for positive objective values \citep{Papadimitriou2000,Zitzler2003}, which we discuss after \Cref{def:epsilon indicator}.

When moving from representations to coverages, the characterization of those is slightly more homogeneous in the literature and aiming for an (in general infinite) approximation $\A$ with $\nd \subseteq \A$.
One of the coverage concepts central to this paper is the enclosure of the nondominated set $\nd$ of \eqref{op:MOP}, which was introduced in \citep{Eichfelder2021}.
We use here the generalized version for general ordering cones from \citep[Definition~4.1]{Eichfelder2026a}, but assume nonempty bound sets.
\begin{definition}
    Let $L,U \subseteq \R^m$ be two nonempty sets with $\nd \subseteq L + K$ and $\nd \subseteq U - K$.
    Then $L$ is called lower bound set, $U$ is called upper bound set, and the set $\enc$ which is given as
    \begin{equation*}
        \enc = \enc(L,U) := (L + K) \cap (U - K) = \bigcup_{l \in L} \; \bigcup_{\substack{u \in U, \\ l \leq_K u}} \; [l,u]
    \end{equation*}
    is called enclosure of the nondominated set $\nd$ of \eqref{op:MOP} given $L$ and $U$.
    \label{def:enclosure}
\end{definition}
We remark that the representation as a union of order intervals is \citep[Lemma~4.6]{Eichfelder2026a}, which we directly included in the definition here.
We also point out that this notion of an upper bound set slightly differs from an upper bound set in the sense of Ehrgott and Gandibleux \citep{Ehrgott2007}, which is usually formed by attainable points such as incumbents, and we relate the two notions after \Cref{def:approximation certificate}.

We call the nonempty sets $L, U \subseteq \R^m$ from \Cref{def:enclosure} matched if $L \cup U \subseteq \enc(L,U)$, that is, if every $l \in L$ lies below some $u \in U$ and every $u \in U$ lies above some $l \in L$, both with respect to $\leq_K$.
Replacing $L$ by the set of its points lying below some $u \in U$ and $U$ by the set of its points lying above some $l \in L$ leaves $\enc(L,U)$ unchanged.
Most enclosure algorithms compute this normalization by design.

To decide when the computation of an enclosure $\enc = \enc(L,U)$ can be terminated, one typically measures its quality through the width $w(\enc)$.
Following \citep[Definition~4.3]{Eichfelder2026a}, this width is defined as the optimal value of
\begin{equation}
    \label{eq:enclosure width}
    \sup \set{t \geq 0}{\exists z \in \R^m \colon z, z+td \in \enc(L,U)},
\end{equation}
which can be rewritten, similar to \citep[Lemma~3.2]{Eichfelder2021}, as the optimal value of
\begin{equation}
    \label{eq:width of A}
    \sup_{l,u} \; \sigma(l,u) \st l \in L, \; u \in U, \; l \leq_K u.
\end{equation}
Here
\begin{equation}
    \label{eq:shortest edge}
    \sigma(l,u) := \max \set{t \geq 0}{l + td \leq_K u} = \max \set{t \geq 0}{u - l - td \in K}
\end{equation}
denotes how far one can move from $l$ in the direction $d$ without leaving the order interval $[l,u]$.
This maximum is finite and attained.

In the default case $K = \R^m_+$ with $d = e$ we have $u - l - te \geq 0$ if and only if $t \leq \min_{i \in [m]} (u_i - l_i)$, so that $\sigma(l,u)$ is the length of the shortest edge of the box $[l,u]$, which is the quantity used in \citep{Eichfelder2021}.
For a polyhedral ordering cone $K = \set{y \in \R^m}{My \geq 0}$ with $M \in \R^{p \times m}$, it is proven in \citep[Lemma~4.7]{Eichfelder2026a} that $\sigma(l,u) = \min_{i \in [p]} (Mu - Ml)_i/(Md)_i$, i.e., a minimum over the $p$ rows of $M$ instead of the $m$ coordinates, while \eqref{eq:shortest edge} does not require polyhedrality of $K$.
We refer to \citep{Eichfelder2021} for a more extensive discussion and motivation of this quality measure, and to \citep[Section~4]{Eichfelder2026a} for its cone-dependent form.
Compactness of $L$ and $U$ makes the Lebesgue measure of the enclosure finite by \eqref{eq:compact intersection}.

Enclosures are not the only way to cover the nondominated set, and we clarify already at this point which coverages the enclosure formalism captures.
We call any set $X \subseteq \R^m$ with $\nd \subseteq X$ a coverage of the nondominated set of \eqref{op:MOP}.
In this paper the word coverage always refers to a set of this kind.
This differs from the coverage of two sets in evolutionary multi-objective optimization, which for instance \citep{Zitzler1999} defines as the fraction of the points of one approximation that are weakly dominated by the points of another one.
It also differs from the coverage error, see \citep{Sayin2000}, which we discuss in the appendix.

Further, we call a set $X \subseteq \R^m$ order-convex if $a,b \in X$ and $a \leq_K y \leq_K b$ imply $y \in X$.
Hence, an order-convex set contains the order interval $[a,b]$ for any two of its points $a \leq_K b$.
As it turns out, order-convexity already characterizes the sets that the enclosure formalism can express.
\begin{lemma}
    \label{lem:coverage order convex}
    Let $X \subseteq \R^m$ be a nonempty set.
    Then there exist nonempty sets $L,U \subseteq \R^m$ with $X = (L + K) \cap (U - K)$ if and only if $X$ is order-convex.
    In that case, one can choose $L := U := X$.
\end{lemma}
\begin{proof}
    First, let $X = (L + K) \cap (U - K)$ for some nonempty sets $L,U \subseteq \R^m$ and let $a,b \in X$ as well as $y \in \R^m$ with $a \leq_K y \leq_K b$.
    Since $a \in L + K$, there exists $l \in L$ with $l \leq_K a \leq_K y$, and hence $y \in L + K$.
    Since $b \in U - K$, there exists $u \in U$ with $y \leq_K b \leq_K u$, and hence $y \in U - K$.
    Thus, $y \in (L + K) \cap (U - K) = X$, so $X$ is order-convex.

    Conversely, let $X$ be order-convex and choose $L := U := X$, which is nonempty by assumption.
    The inclusion $X \subseteq (X + K) \cap (X - K)$ is immediate.
    For the reverse inclusion, let $y \in (X + K) \cap (X - K)$.
    Then there exist $a,b \in X$ with $a \leq_K y$ and $y \leq_K b$, so order-convexity of $X$ yields $y \in X$.
\end{proof}
In particular, a coverage $X$ of $\nd$ is an enclosure in the sense of \Cref{def:enclosure} if and only if it is order-convex, in which case the bound sets $L := U := X$ can be used, and these are compact whenever $X$ is.

We also extend the region-intrinsic formulation of the width of an enclosure \eqref{eq:enclosure width} to arbitrary order-convex sets $X$ as
\begin{equation}
    \label{eq:region width}
    w(X) := w_d(X) := \sup \set{t \geq 0}{\exists z \in \R^m \colon z, z+td \in X},
\end{equation}
with the convention $w(\emptyset) := -\infty$, as well as the volume $\vol(X) := \Lambda(X)$, which is finite whenever $X$ is bounded.
For enclosures, the supremum in \eqref{eq:region width} coincides with the optimal value of the pairwise formulation \eqref{eq:width of A} for arbitrary nonempty sets $L,U \subseteq \R^m$ and without further assumptions, see \citep[Lemma~3.2]{Eichfelder2021} for the default case and \citep[Lemma~4.6]{Eichfelder2026a} in general.
In particular, the width of an enclosure depends on the region $\enc(L,U)$ only, and not on the bound sets used to represent it.

A common way to compute the bound sets for an enclosure, is to make use of so-called local upper and local lower bounds.
The local bound concept together with the corresponding algorithms for the natural ordering cone was provided in \citep{Klamroth2015}, see also \citep{Daechert2017,Forget2022}.
A first generalization of this concept to enable warm starting of enclosure algorithms was presented in \citep[Definitions~4.1 and~4.2]{Eichfelder2023}.
We combine that one with the generalization to an arbitrary ordering cone from \citep[Definitions~3.5 and~3.28]{Eichfelder2026a}.

In the following, let $B \subseteq \R^m$ denote an arbitrary area of interest with $\inner(B) \neq \emptyset$.
The area of interest bounds the part of the criterion space where a method searches for potentially nondominated points.
For $K = \R^m_+$, a typical choice is a box $B = [l^\prime,u^\prime]$ with $l^\prime$ strictly below the ideal point and $u^\prime$ strictly above the nadir point of $\nd$, so that $\nd \subseteq \inner(B)$.
In \Cref{section:volume measures,section:gaps to volumes}, the upper bounds of the area of interest also serve as the reference set of the hypervolume indicator.
\begin{definition}
    Let $N \subseteq \inner(B)$ be a finite and stable set.
    Then the lower search region for $N$ is $s(N) := \set{y \in \inner(B)}{y^\prime \not \leq_K y \text{ for every } y^\prime \in N} = \inner(B) \setminus (N + K)$ and the lower search zone for some $u \in \R^m$ is $c(u) := \inner(B) \cap (\{u\} - \inner(K))$.
    A set $U=U(N) \subseteq B$ is called local upper bound set given $N$ if
    \begin{enumerate}
        \item $s(N) = \bigcup_{u \in U(N)} c(u)$,
        \item $c(u^1) \not \subseteq c(u^2) \text{ for all } u^1,u^2 \in U(N),\, u^1 \neq u^2$.
    \end{enumerate}
    Each point $u \in U(N)$ is called a local upper bound (LUB).
    \label{def:Generalized Local Upper Bound}
\end{definition}

\pagebreak
\begin{definition}
    Let $N \subseteq \inner(B)$ be a finite and stable set.
    Then the upper search region for $N$ is $S(N) := \set{y \in \inner(B)}{y^\prime \not \geq_K y \text{ for every } y^\prime \in N} = \inner(B) \setminus (N - K)$ and the upper search zone for some $l \in \R^m$ is $C(l) := \inner(B) \cap (\{l\} + \inner(K))$.
    A set $L=L(N) \subseteq B$ is called local lower bound set given $N$ if
    \begin{enumerate}
        \item $S(N) = \bigcup_{l \in L(N)} C(l)$,
        \item $C(l^1) \not \subseteq C(l^2) \text{ for all } l^1,l^2 \in L(N),\, l^1 \neq l^2$.
    \end{enumerate}
    Each point $l \in L(N)$ is called a local lower bound (LLB).
    \label{def:Generalized Local Lower Bound}
\end{definition}

For a slightly different interpretation of the properties of local upper bounds, we first record an elementary identity that is used repeatedly throughout this paper.
\begin{lemma}
    \label{lem:interior of lower set}
    For every nonempty set $U \subseteq \R^m$ it holds that
    \begin{equation*}
        \inner(U - K) = \bigcup_{u \in U} \big(\{u\} - \inner(K)\big) = \set{y \in \R^m}{\exists u \in U \colon y <_K u},
    \end{equation*}
    and symmetrically $\inner(L + K) = \bigcup_{l \in L} (\{l\} + \inner(K)) = \set{y \in \R^m}{\exists l \in L \colon l <_K y}$ for every nonempty $L \subseteq \R^m$.
\end{lemma}
\begin{proof}
    The inclusion $\supseteq$ holds since $\{u\} - \inner(K)$ is open and contained in $U - K$ for every $u \in U$.
    For $\subseteq$ let $y \in \inner(U - K)$ and $\eta > 0$ with $y + \eta d \in U - K$.
    Then there exists $u \in U$ with $u - y - \eta d \in K$, and hence $u - y \in \{\eta d\} + K \subseteq \inner(K)$.
    The second identity follows by symmetry and the fact that $-K$ is again a closed, convex, pointed and solid cone with $-d \in \inner(-K)$.
\end{proof}
Together with \Cref{def:Generalized Local Upper Bound} this shows that not only the remaining search region, but also the excluded region (within the area of interest) can be characterized via a local upper bound set.
\begin{corollary}
    \label{cor:local upper bounds present}
    Let $N \subseteq \inner(B)$ be finite and stable with local upper bound set $U(N)$ as in \Cref{def:Generalized Local Upper Bound}.
    Then it holds that
    \begin{equation*}
        (N + K) \cap \inner(B) = \big(\R^m \setminus \inner(U(N) - K)\big) \cap \inner(B).
    \end{equation*}
\end{corollary}

At least one of the two inclusions of \Cref{cor:local upper bounds present} still holds without the restriction to the area of interest $B$.
\begin{lemma}
    \label{lem:local upper bounds exclude}
    Let $N \subseteq \inner(B)$ be finite and stable with local upper bound set $U(N)$ as in \Cref{def:Generalized Local Upper Bound}.
    Then it holds that
    \begin{equation*}
        N + K \; \subseteq \; \R^m \setminus \inner\big(U(N) - K\big).
    \end{equation*}
\end{lemma}
\begin{proof}
    Let $y \in N + K$ and assume that $y \in \inner(U(N) - K)$.
    By \Cref{lem:interior of lower set} there exists $u \in U(N)$ with $y <_K u$, and by $y \in N + K$ there exists $z \in N$ with $z \leq_K y <_K u$.
    Since $z \in \inner(B)$, this yields $z \in c(u)$, and \Cref{def:Generalized Local Upper Bound}~(i) gives $z \in s(N) = \inner(B) \setminus (N + K)$, which contradicts $z \in N + K$.
\end{proof}

We later use \Cref{cor:local upper bounds present} and \Cref{lem:local upper bounds exclude} to pass from the region $\A + K$ generated by a finite representation $\A \subseteq \R^m$ to the region described by its local upper bounds, see \Cref{thm:paradigms}~(i), \Cref{lem:representation to enclosure} and \Cref{lem:certified interval enclosure}.

The two conditions of \Cref{def:Generalized Local Upper Bound,def:Generalized Local Lower Bound} enforce neither the existence nor the finiteness of a local bound set, which is mainly due to making use of a general ordering cone $K$.
Thus, we briefly summarize the findings on existence, finiteness and uniqueness of local bound sets from \citep{Eichfelder2026a}.
All results there are stated for an initial area of interest $B$ that is an order interval, which we mention as an explicit assumption in the following.

\begin{itemize}
    \item For $K = \R^m_+$ and $B$ an order interval, the local upper bound set given a finite and stable set $N$ is unique and finite, see \citep[Proposition~3.1]{Klamroth2015} and \citep[Lemma~3.12]{Eichfelder2026a}.
    \item The same holds for a simplicial ordering cone $K = \set{y \in \R^m}{My \geq 0}$ and $B$ an order interval, where $U(N) = \set{M^{-1}w}{w \in U(MN,\R^m_+)}$, see \citep[Theorem~3.24 and Corollary~3.26]{Eichfelder2026a}.
    \item For a polyhedral ordering cone $K = \set{y \in \R^m}{My \geq 0}$ with $M \in \R^{p \times m}$ and $p > m$, finiteness fails already for an order interval, since \citep[Examples~3.13 and~3.19]{Eichfelder2026a} exhibit a finite and stable set $N$ for which no finite local upper bound set exists.
    \item For $K = \R^m_+$ and $B = \enc(L^\prime,U^\prime)$ with finite and stable bound sets uniqueness is not guaranteed, but a finite set satisfying \Cref{def:Generalized Local Upper Bound} is obtained from $U(\emptyset) := U^\prime$ by iterating the update algorithms of \citep{Klamroth2015}, see \citep[Lemma~4.6]{Eichfelder2023}.
\end{itemize}

Since we focus our work not only on enclosures defined by local bound sets, but arbitrary order-convex coverages, we can in general consider an initial area of interest $B$ with weaker assumptions.

\begin{assumption}
    \label{ass:initialization of B}
    The initial area of interest $B \subseteq \R^m$ is given as the enclosure
    \begin{equation*}
        B:=\enc(L^\prime,U^\prime) = (L^\prime + K) \cap (U^\prime - K)
    \end{equation*}
    where $L^\prime,U^\prime \subseteq \R^m$ denote two nonempty and compact sets of lower and upper bounds as in \Cref{def:enclosure}.
    Further, it holds that $\nd \subseteq \inner(B)$.
\end{assumption}
By \eqref{eq:compact intersection}, the area of interest $B$ is then compact and of finite Lebesgue measure.
Besides that, our results use that $B$ is order-convex and that $\Lambda(\partial B) = 0$, both of which come from its enclosure structure.
In general, neither finiteness nor stability of $L^\prime$ and $U^\prime$ is needed.

At least existence results for local upper bound sets can still be formulated under \Cref{ass:initialization of B} if $B$ is in addition regular closed, i.e., $B = \cl(\inner(B))$.
\begin{lemma}
    \label{lem:lub existence}
    Let $B$ satisfy \Cref{ass:initialization of B} with $B = \cl(\inner(B))$, and let $N \subseteq \inner(B)$ be finite and stable.
    Then the set
    \begin{equation*}
        U(N) := \set{u \in \R^m}{u \text{ is a maximal element of } \cl(s(N)) \text{ w.r.t. } K \text{ and } c(u) \neq \emptyset}
    \end{equation*}
    is a local upper bound set given $N$ in the sense of \Cref{def:Generalized Local Upper Bound}.
\end{lemma}
\begin{proof}
    By our assumptions, $B$ and $\cl(s(N))$ are compact, and since $K$ is pointed, the maximal elements of $\cl(s(N))$ with respect to $K$ exist and dominate every element of $\cl(s(N))$, see \citep[Theorems~3.2.3 and~3.2.10]{Sawaragi1985}.
    Regular closedness gives $U(N) \subseteq \cl(s(N)) \subseteq \cl(\inner(B)) = B$.

    For condition (i) of \Cref{def:Generalized Local Upper Bound}, let $z \in s(N)$.
    Since $s(N) = \inner(B) \setminus (N+K)$ is open, there exists $u \in s(N)$ with $u - z \in \inner(K)$, and a maximal element $\bar u$ of $\cl(s(N))$ with $u \leq_K \bar u$ satisfies $\bar u - z \in \inner(K)$, so $z \in c(\bar u) \neq \emptyset$ and hence $\bar u \in U(N)$.
    Conversely, let $u \in U(N)$ and $z \in c(u)$.
    If $z \in N + K$, then $z = \hat y + k$ for some $\hat y \in N$ and $k \in K$, while $u - z \in \inner(K)$ gives $u \in \{\hat y\} + \inner(K) \subseteq \inner(N+K)$, which contradicts $u \in \cl(s(N))$ by \citep[Lemma~3.15]{Eichfelder2026a}, whose proof uses only compactness and regular closedness of $B$.
    Hence $z \in s(N)$.

    Condition (ii) of \Cref{def:Generalized Local Upper Bound} holds since two distinct maximal elements of $\cl(s(N))$ are incomparable by definition.
    Hence, their associated search zones are not subsets one another, and $U(N)$ is a local upper bound set given $N$.
\end{proof}

Regular closedness of the area of interest is not given for arbitrary areas of interest satisfying \Cref{ass:initialization of B}, but it is given as soon as the bound sets defining it are finite.
\begin{lemma}
    \label{lem:enclosure regular closed}
    Let $B = \enc(L^\prime,U^\prime)$ satisfy \Cref{ass:initialization of B} with $L^\prime,U^\prime$ in addition finite, and assume that $l <_K u$ holds for all $l \in L^\prime$ and $u \in U^\prime$ with $l \leq_K u$.
    Then it holds that $B = \cl(\inner(B))$.
\end{lemma}
\begin{proof}
    By \Cref{def:enclosure} the set $B$ is the union of the finitely many order intervals $[l,u]$ with $l \in L^\prime$, $u \in U^\prime$ and $l \leq_K u$, and by assumption each of these satisfies $l <_K u$.
    Fix such a pair and put $z := l + \tfrac{1}{2}(u-l)$, so that $z \in \inner([l,u])$.
    For $y \in [l,u]$ and $\varepsilon \in (0,1]$ it is $y_\varepsilon := (1-\varepsilon)y + \varepsilon z \in \inner([l,u])$ with $y_\varepsilon \to y$ as $\varepsilon \downarrow 0$.
    Hence $[l,u] = \cl(\inner([l,u]))$.
    Since a finite union commutes with taking closures, this yields
    \begin{equation*}
        B = \bigcup_{l \in L^\prime,u \in U^\prime} \cl\big(\inner([l,u])\big) = \cl\Big( \bigcup_{l \in L^\prime,u \in U^\prime} \inner([l,u]) \Big) \subseteq \cl(\inner(B)),
    \end{equation*}
    and the reverse inclusion holds since $B$ is closed.
\end{proof}
Together with \Cref{lem:enclosure regular closed}, \Cref{lem:lub existence} therefore applies to every area of interest that is built from finite bound sets, which is the standard situation in many enclosure algorithms.

The following lemma is a slight modification of \citep[Theorems~3.17 and ~3.20]{Eichfelder2026a} for more general areas of interest $B$ than an order interval and relates local bound sets to the bound sets of an enclosure.
\begin{lemma}
    \label{lem:local upper bounds valid}
    Let $B$ satisfy \Cref{ass:initialization of B} and let $N^1 \subseteq \mathcal{P} \cap \inner(B)$ and $N^2 \subseteq \inner(B) \setminus (f(S) + \inner(K))$ be finite, nonempty and stable sets with local upper bound set $U(N^1)$ and local lower bound set $L(N^2)$.
    Then it holds that $\nd \subseteq (\cl(U(N^1)) - K) \cap (\cl(L(N^2)) + K)$, so $\cl(U(N^1))$ is an upper bound set and $\cl(L(N^2))$ is a lower bound set for $\nd$ in the sense of \Cref{def:enclosure}.
\end{lemma}
\begin{proof}
    We start with the local upper bound set $U(N^1)$ and first show that $\nd \subseteq N^1 \cup s(N^1)$.
    Let $\bar y \in \nd$, so that $\bar y \in \inner(B)$ by \Cref{ass:initialization of B}.
    If no $a \in N^1$ satisfies $a \leq_K \bar y$, then $\bar y \in \inner(B) \setminus (N^1 + K) = s(N^1)$.
    Otherwise, there exists $a \in N^1$ with $a \leq_K \bar y$, and $a \in \mathcal{P} = \nd + K$ by \Cref{lem:external stability}.
    Hence, there exists $\hat y \in \nd$ with $\hat y \leq_K a \leq_K \bar y$, so that $\bar y \in \nd$ forces $\hat y = \bar y$, and hence $a = \bar y \in N^1$.
    Since $c(u) \subseteq \{u\} - K$ for every $u \in U(N^1)$, \Cref{def:Generalized Local Upper Bound}~(i) gives
    \begin{equation*}
        s(N^1) = \bigcup_{u \in U(N^1)} c(u) \subseteq U(N^1) - K,
    \end{equation*}
    so that it remains to show $N^1 \subseteq \cl(U(N^1)) - K$.

    Let $z \in N^1 \subseteq \inner(B)$.
    As $\inner(B)$ is open, there exists $\bar\varepsilon > 0$ with $z - \varepsilon d \in \inner(B)$ for all $\varepsilon \in (0,\bar\varepsilon)$.
    For such $\varepsilon$ we have $z - \varepsilon d \notin N^1 + K$, since $a \leq_K z - \varepsilon d$ for some $a \in N^1$ would give $a \leq_K z - \varepsilon d <_K z$, hence $a \neq z$ with $a \leq_K z$, contradicting stability of $N^1$.
    Thus $z - \varepsilon d \in s(N^1)$, and by \Cref{def:Generalized Local Upper Bound}~(i) there exist $u^\varepsilon \in U(N^1)$ and $k^\varepsilon \in \inner(K)$ with $z - \varepsilon d = u^\varepsilon - k^\varepsilon$.
    By \Cref{ass:initialization of B} and \eqref{eq:compact intersection} the area of interest $B$ is compact, so $\cl(U(N^1)) \subseteq B$ is compact as well.
    Hence there exists a sequence $\varepsilon_j \downarrow 0$ with $u^{\varepsilon_j} \to \bar u \in \cl(U(N^1))$, and
    \begin{equation*}
        \bar u - z = \lim_{j \to \infty} \big(u^{\varepsilon_j} + \varepsilon_j d - z\big) = \lim_{j \to \infty} k^{\varepsilon_j} \in K,
    \end{equation*}
    since $K$ is closed. This yields $z \in \{\bar u\} - K \subseteq \cl(U(N^1)) - K$ and concludes the proof for $\nd \subseteq \cl(U(N^1)) - K$.

    For the local lower bound set $L(N^2)$ we first show that $\nd \subseteq \cl(S(N^2))$.
    Let $\bar y \in \nd$ and assume that $\bar y \notin S(N^2)$, so that $\bar y \in N^2 - K$.
    Define $y^t := \bar y + \tfrac{1}{t}d$ for $t \in \N$.
    Since $\inner(B)$ is open and $y^t \to \bar y \in \inner(B)$, there exists $t_0 \in \N$ with $y^t \in \inner(B)$ for all $t \geq t_0$.
    Moreover, $y^t \in \{\bar y\} + \inner(K) \subseteq f(S) + \inner(K)$ for all $t \geq t_0$.
    On the other hand, $(N^2 - K) \cap (f(S) + \inner(K)) = \emptyset$, since $N^2 \cap (f(S) + \inner(K)) = \emptyset$.
    Hence, $y^t \notin N^2 - K$, so that $y^t \in \inner(B) \setminus (N^2 - K) = S(N^2)$ for all $t \geq t_0$, and $y^t \to \bar y$ yields $\bar y \in \cl(S(N^2))$.

    Since $C(l) \subseteq (\{l\} + K) \cap B$ for every $l \in L(N^2)$, \Cref{def:Generalized Local Lower Bound}~(i) gives
    \begin{equation*}
        S(N^2) = \bigcup_{l \in L(N^2)} C(l) \subseteq \big(L(N^2) + K\big) \cap B,
    \end{equation*}
    so that it remains to show $\cl\big((L(N^2) + K) \cap B\big) \subseteq \cl(L(N^2)) + K$.
    Let $y^0$ be an element of the left hand side and choose sequences $(l^t)_\N \subseteq L(N^2)$ and $(k^t)_\N \subseteq K$ with $l^t + k^t \in B$ for all $t \in \N$ and $l^t + k^t \to y^0$.
    Since $L(N^2) \subseteq B$ and $B$ is compact, the set $B - L(N^2)$ is bounded, and $k^t = (l^t + k^t) - l^t \in B - L(N^2)$.
    Hence there exists a subsequence with $k^{t_j} \to \bar k$, and $\bar k \in K$ since $K$ is closed.
    Then $l^{t_j} = (l^{t_j} + k^{t_j}) - k^{t_j} \to y^0 - \bar k =: \bar l \in \cl(L(N^2))$, so that $y^0 = \bar l + \bar k \in \cl(L(N^2)) + K$.
    Altogether, $\nd \subseteq \cl(S(N^2)) \subseteq \cl\big((L(N^2) + K) \cap B\big) \subseteq \cl(L(N^2)) + K$.
\end{proof}
The closures in \Cref{lem:local upper bounds valid} may be omitted as soon as the two local bound sets are closed and we make this a standing assumption for this paper.
\begin{assumption}
    \label{ass:local bound sets}
    Whenever a local upper bound set $U(N)$ as in \Cref{def:Generalized Local Upper Bound} or a local lower bound set $L(N)$ as in \Cref{def:Generalized Local Lower Bound} appears in the following, we assume that it exists and is closed.
\end{assumption}
We assume that \Cref{ass:local bound sets} holds throughout the remainder of this paper without explicitly mentioning it again.
In particular, when also \Cref{ass:initialization of B} holds, \Cref{lem:local upper bounds valid} then reads $\nd \subseteq (U(N^1) - K) \cap (L(N^2) + K)$, so that $U(N^1)$ is an upper bound set and $L(N^2)$ is a lower bound set for $\nd$ in the sense of \Cref{def:enclosure}, which recovers \citep[Corollaries~3.18 and~3.31]{Eichfelder2026a}.

Several arguments in this paper decompose a set along the direction $d$, so we fix that decomposition once.
Let $\vfun{\iota}{m-1}{m}$ be linear and injective with $d \notin \iota(\R^{m-1})$, so that every $y \in \R^m$ has a unique decomposition $y = \iota(v) + td$ with $v \in \R^{m-1}$ and $t \in \R$.

\pagebreak
\noindent Define
\begin{equation}
    \label{eq:diagonal fibres}
    \Phi(v,t) := \iota(v) + td, \qquad \pi(\Phi(v,t)) := v \; \text{(i.e., the induced projection)},
\end{equation}
where $\Phi \colon \R^{m-1} \times \R \to \R^m$ and $\vfun{\pi}{m}{m-1}$.
The map $\Phi$ is a linear bijection, and we scale $\iota$ so that $\encbs{\det \Phi} = 1$, which is always possible and makes $\Phi$ preserve the Lebesgue measure.
By construction it satisfies $\Phi(v,t_2) = \Phi(v,t_1) + (t_2 - t_1)d$.
For measurable $X \subseteq \R^m$ we call $F_v(X) := \set{t \in \R}{\Phi(v,t) \in X}$ the fibre of $X$ over $v \in \R^{m-1}$, and the theorem of Tonelli gives $\Lambda(X) = \int_{\R^{m-1}} \Lambda_1(F_v(X)) \, \mathrm{d}v$, where $\Lambda_k$ denotes the Lebesgue measure on $\R^k$.
In the default case $K = \R^m_+$ with $d = e$ we can choose $\iota(v) := (v_1,\ldots,v_{m-1},0)$ and recover the diagonal decomposition
\begin{equation*}
    \pi(y) = (y_1 - y_m, \ldots, y_{m-1} - y_m), \qquad \Phi(v,t) = (v_1 + t, \ldots, v_{m-1} + t, t)
\end{equation*}
with $\encbs{\det \Phi} = 1$.
A first consequence is that the boundary of an order-convex set is negligible, which we use whenever a statement about an interior is turned into one about the set itself.
\begin{lemma}
    \label{lem:null boundary}
    Let $A \subseteq \R^m$ be an upper set or a lower set.
    Then it holds that $\Lambda(\partial A) = 0$.
    In particular, $\Lambda\big(\partial ((L + K) \cap (U - K))\big) = 0$ for all nonempty sets $L,U \subseteq \R^m$, so that the boundary of every order interval and the boundary of every enclosure is a Lebesgue null set.
\end{lemma}
\begin{proof}
    Let $D \subseteq \R^m$ be a lower set and let $\lambda > 0$.
    Since $d \in \inner(K)$, there exists some $\rho > 0$ with $d + \ball_\rho \subseteq K$, where $\ball_\rho$ denotes the closed norm ball of radius $\rho$ with respect to $\norm{\cdot}_\infty$, and hence $\lambda d + \ball_{\lambda \rho} \subseteq K$.
    We first show that $\cl(D) - \lambda d \subseteq \inner(D)$.
    Let $y \in \cl(D)$ and let $y^\prime \in D$ with $\norm{y^\prime-y}_\infty < \lambda \rho/2$.
    Every $z \in \R^m$ with $\norm{z - (y - \lambda d)}_\infty < \lambda \rho/2$ can be written as $z = y - \lambda d + w$ with $\norm{w}_\infty < \lambda \rho / 2$, so that
    \begin{equation*}
        y^\prime - z = \lambda d + (y^\prime - y) - w \in \lambda d + \ball_{\lambda \rho} \subseteq K.
    \end{equation*}
    Hence, $z \leq_K y^\prime$ and therefore $z \in D - K \subseteq D$, so $y - \lambda d \in \inner(D)$.

    Now let $v \in \R^{m-1}$ and suppose $t_1 < t_2$ both lie in the fibre $F_v(\partial D)$.
    From $\Phi(v,t_2) \in \partial D \subseteq \cl(D)$ and $\Phi(v,t_1) = \Phi(v,t_2) - (t_2-t_1)d$ we obtain $\Phi(v,t_1) \in \inner(D)$, which contradicts $\Phi(v,t_1) \in \partial D$.
    Hence, every fibre of $\partial D$ contains at most one point, and since $\partial D$ is closed and therefore measurable, the fibre decomposition gives $\Lambda(\partial D) = 0$.
    The result for upper sets follows due to symmetry.
    The final observation follows since $L + K$ is an upper set and $U - K$ is a lower set, so $\partial ((L + K) \cap (U - K)) \subseteq \partial(L + K) \cup \partial(U - K)$ is a null set.
\end{proof}

\section{Approximation certificates and refinement}
\label{section:certificates}
The output of approximation algorithms for the nondominated set of \eqref{op:MOP} usually supports two claims about the criterion space.
It claims that a certain region of the criterion space contains no nondominated points, and it admits a certain region as the one in which nondominated points may still lie.
A finite set of attainable points supports the first kind through dominance, an enclosure supports the first kind through its upper bound set and the second through its lower bound set, a polyhedral sandwich supports both through its two polyhedra, and the open node list of a branch-and-bound method supports both through its incumbents and the relaxations of its nodes.

This section establishes a common framework based on these two regions, which we call an approximation certificate.
We show that each of the four approximation methods mentioned above indeed presents such a pair.
What is more, we show that these approximation certificates carry a partial order that formalizes refinement, and that for finite representations this order is the relation of weak dominance of Zitzler et al.\ \citep{Zitzler2003}.
The quality measures discussed in the upcoming \Cref{section:gap measures,section:volume measures} are then functionals of approximation certificates, and their monotonicity along that order makes them measures of progress for approximation algorithms.

Throughout, we use the following property of closed upper and lower sets.
\begin{lemma}
    \label{lem:regular closed}
    Every closed upper set $A \subseteq \R^m$ satisfies $A = \cl(\inner(A))$, and so does every closed lower set.
\end{lemma}
\begin{proof}
    Since $d \in \inner(K)$, there exists some $\rho > 0$ with $d + \ball_\rho \subseteq K$ and hence $td + \ball_{t\rho} \subseteq K$ for every $t > 0$.
    Let $x \in A$ and $t > 0$.
    Every $z \in \R^m$ with $\norm{z - (x+td)}_\infty < t\rho$ satisfies $z - x \in td + \ball_{t\rho} \subseteq K$, so the ball of radius $t\rho$ around $x + td$ is contained in $x + K \subseteq A$ and thus $x + td \in \inner(A)$.
    Letting $t \downarrow 0$ gives $x \in \cl(\inner(A))$, and the reverse inclusion holds since $A$ is closed.
    The result for lower sets follows by symmetry.
\end{proof}

\begin{figure}[tb]
    \centering
    \begin{subfigure}{0.47\textwidth}
        \centering
        \includegraphics[scale=1.2]{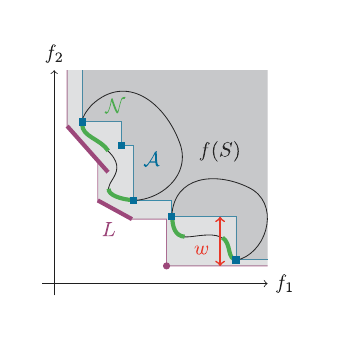}
        \caption{Before update of incumbent and lower bound set}
    \end{subfigure}
    \begin{subfigure}{0.47\textwidth}
        \centering
        \includegraphics[scale=1.2]{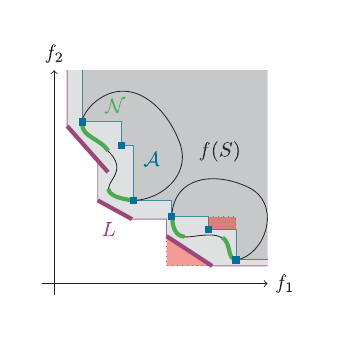}
        \caption{After update of incumbent and lower bound set}
    \end{subfigure}
    \caption{Approximation certificates for $m = 2$, $K = \R^2_+$ and $d = e$ with lower bound set $L \subseteq \R^2$ in purple, finite set $\A \subseteq f(S)$ of attainable points in blue, and approximation certificate $\mathcal{C}$ as in \Cref{thm:paradigms}~(v) with excluded region $\mathcal{I} = \A + K$ (dark grey) and admitted region $\mathcal{O} = L + K$.
        The coverage region $X = \mathcal{O} \setminus \inner(\mathcal{I})$ is shaded in light grey and contains the nondominated set $\nd$ (highlighted in green).
        The red arrow in (a) shows the width $w = w(X) = \delta_e(\mathcal{I} \mid \mathcal{O})$, see \Cref{thm:width equals gap}.
        The certificate in (b) refines the one from (a) and is obtained by one additional incumbent and an improved lower bound set.
        Its coverage region is a subset of the original one in (a), reduced by the area shaded in red, see also \Cref{cor:order and region}.}
    \label{fig:certificate}
\end{figure}

The following definition formalizes the two claims that approximation algorithms yield about the criterion space in terms of surely dominated and potentially nondominated areas.
\begin{definition}
    \label{def:approximation certificate}
    An approximation certificate for \eqref{op:MOP} is a pair $\mathcal{C} = (\mathcal{I},\mathcal{O})$ of closed upper sets with $\inner(\mathcal{I}) \neq \R^m, \mathcal{I} \neq \emptyset$, and $\mathcal{O} \neq \emptyset$ such that
    \begin{equation*}
        \nd \cap \inner(\mathcal{I}) = \emptyset \qquad \text{and} \qquad \mathcal{P} \subseteq \mathcal{O}.
    \end{equation*}
    The coverage region associated with $\mathcal{C}$ is $X(\mathcal{C}) := \mathcal{O} \setminus \inner(\mathcal{I})$, and $\mathcal{C}$ is called attainable if $\mathcal{I} \subseteq \mathcal{P}$.
\end{definition}
In other words, $\mathcal{I}$ is a region whose interior a method has certified to contain no nondominated point, and $\mathcal{O}$ is a region that contains all nondominated points.
We call $\mathcal{I}$ the excluded and $\mathcal{O}$ the admitted region of $\mathcal{C}$, and provide an illustration in \Cref{fig:certificate}.
Only the interior of $\mathcal{I}$ has to be free of nondominated points, since the generators of $\mathcal{I}$, e.g., a finite set of attainable points, may be nondominated themselves and then lie on the boundary of $\mathcal{I}$.
Since $\mathcal{O}$ is an upper set and $\mathcal{P} = \nd + K$, the condition $\mathcal{P} \subseteq \mathcal{O}$ is equivalent to $\nd \subseteq \mathcal{O}$.
Attainability means that every excluded point is dominated by or equal to an attainable point $f(x)$ for some $x \in S$.

One can think of $\mathcal{I}$ and $\mathcal{O}$ as inner and outer approximations of $\mathcal{P}$, which is what they are for an attainable certificate.
In general, however, $\mathcal{I} \not\subseteq \mathcal{P}$ is possible, see \Cref{thm:paradigms}~(iii).
For $\mathcal{I} = U + K$ and $\mathcal{O} = L + K$, the two conditions of \Cref{def:approximation certificate} are the defining inclusions of an upper bound set $U$ and a lower bound set $L$ in the sense of Ehrgott and Gandibleux \citep{Ehrgott2007}, whose upper bound sets differ from those of \Cref{def:enclosure}.
Naturally, the coverage region $X(\mathcal{C})$ of an approximation certificate $\mathcal{C}$ is an enclosure of the nondominated set $\nd$.

\pagebreak
\begin{lemma}
    \label{lem:certificate region}
    Let $\mathcal{I}, \mathcal{O} \subseteq \R^m$ be closed upper sets and put $X := \mathcal{O} \setminus \inner(\mathcal{I})$.
    Then it holds that
    \begin{enumerate}
        \item $X + K \subseteq \mathcal{O}$ and $X - K \subseteq \R^m \setminus \inner(\mathcal{I})$,
        \item $X$ is closed and order-convex,
        \item If $(\mathcal{I},\mathcal{O})$ is an approximation certificate for \eqref{op:MOP}, then $\nd \subseteq X$ and $X$ is a nonempty enclosure of $\nd$ with $X = \enc(X,X)$.
        \item If $(\mathcal{I},\mathcal{O})$ is an approximation certificate for \eqref{op:MOP} and $B$ is as in \Cref{ass:initialization of B}, then $X \cap B$ is nonempty, compact, and order-convex.
    \end{enumerate}
\end{lemma}
\begin{proof}
    The first inclusion of (i) follows immediately from $X \subseteq \mathcal{O}$ and $\mathcal{O}$ being an upper set.
    For the second one, we use that $\inner(\mathcal{I})$ is an upper set.
    Hence its complement $\R^m \setminus \inner(\mathcal{I})$ is a lower set containing $X$, which yields $X - K \subseteq \R^m \setminus \inner(\mathcal{I})$.

    For (ii), closedness holds since $\mathcal{O}$ is closed and $\inner(\mathcal{I})$ is open.
    To prove order-convexity let $a,b \in X$ and $y \in \R^m$ with $a \leq_K y \leq_K b$.
    Then $y \in \mathcal{O}$ since $\mathcal{O}$ is an upper set containing $a$, and $y \notin \inner(\mathcal{I})$ since $\R^m \setminus \inner(\mathcal{I})$ is a lower set containing $b$.
    Thus, $y \in X$ and $X$ is order-convex.

    Finally, let $(\mathcal{I},\mathcal{O})$ be an approximation certificate for \eqref{op:MOP}.
    By definition, we have $\nd \subseteq \mathcal{P} \subseteq \mathcal{O}$ and $\nd \cap \inner(\mathcal{I}) = \emptyset$, so $\nd \subseteq X$, and $X \neq \emptyset$ since $\nd \neq \emptyset$.
    Since $X$ is order-convex, \Cref{lem:coverage order convex} gives $X = \enc(X,X)$ and $X$ is an enclosure of $\nd$.

    For (iv), the set $X \cap B$ contains $\nd$ by (iii) and \Cref{ass:initialization of B}, and it is compact as the intersection of the closed set $X$ with the compact set $B$.
    It is order-convex as the intersection of the two order-convex sets $X$ and $B$, the latter by \Cref{lem:coverage order convex}.
\end{proof}

In practice, a certificate $\mathcal{C} = (\mathcal{I},\mathcal{O})$ is built from finite data, and we call a set that builds one of its components a generator.
There are three ways in which this usually happens.
First, a set $\A \subseteq f(S)$ of attainable points that generates the excluded region $\A + K$ by dominance.
Second, a lower bound set $L$, e.g., obtained from relaxations, that generates the admitted region $L + K$.
And third, an upper bound set $U$ as in \Cref{def:enclosure}, e.g., a set of local upper bounds, that generates the excluded region $\R^m \setminus \inner(U - K)$.
\begin{lemma}
    \label{lem:presentation}
    Let $\A, L, U \subseteq \R^m$ be nonempty and compact.
    \begin{enumerate}
        \item The set $\mathcal{I} := \A + K$ is a closed upper set with $\inner(\mathcal{I}) \neq \R^m$, and $\mathcal{I} \subseteq \mathcal{P}$ holds if and only if $\A \subseteq \mathcal{P}$.
        \item The set $\mathcal{O} := L + K$ is a nonempty closed upper set, and $\mathcal{P} \subseteq \mathcal{O}$ holds if and only if $\nd \subseteq L + K$.
        \item The set $\mathcal{I} := \R^m \setminus \inner(U - K)$ is a closed upper set with $\inner(\mathcal{I}) \neq \R^m$ and $\R^m \setminus \inner(\mathcal{I}) = U - K$, and $\nd \cap \inner(\mathcal{I}) = \emptyset$ holds if and only if $\nd \subseteq U - K$.
        \item If the conditions $\nd \subseteq L + K$ of (ii) and $\nd \subseteq U - K$ of (iii) are satisfied, then $\mathcal{C} := (\mathcal{I},\mathcal{O})$ with $\mathcal{I} := \R^m \setminus \inner(U - K)$ and $\mathcal{O} := L + K$ satisfies $X(\mathcal{C}) = \enc(L,U)$.
    \end{enumerate}
\end{lemma}
\begin{proof}
    For (i), the set $\A + K$ is closed as the sum of a compact and a closed set, and it is an upper set.
    Since $\A$ is compact and $K$ is pointed, we also have $\inner(\mathcal{I}) \neq \R^m$.
    The equivalence of $\mathcal{I} \subseteq \mathcal{P}$ and $\A \subseteq \mathcal{P}$ holds since $\mathcal{P}$ is an upper set.

    Closedness and $\mathcal{O}$ being an upper set in (ii) follows the same argument as (i), and the equivalence statement of (ii) uses $\mathcal{P} = \nd + K$ and the upper set property of $L + K$.

    For (iii), let $D := U - K$.
    Then $D$ is closed and a lower set, so $\inner(D)$ is a lower set, and $\mathcal{I} = \R^m \setminus \inner(D)$ is a closed upper set.
    Applying \Cref{lem:regular closed} to $D$ yields $D = \cl(\inner(D))$, hence
    \begin{equation*}
        \R^m \setminus \inner(\mathcal{I}) = \cl\big(\R^m \setminus \mathcal{I}\big) = \cl(\inner(D)) = D = U - K.
    \end{equation*}
    Moreover, since $U$ is nonempty, $\inner(\mathcal{I}) \neq \R^m$.
    Finally $\inner(\mathcal{I}) = \R^m \setminus D$, so $\nd \cap \inner(\mathcal{I}) = \emptyset$ hold if and only if $\nd \subseteq D$.

    Combining (ii) and (iii), we obtain (iv) with $X((\mathcal{I},\mathcal{O})) = \enc(L,U)$.
\end{proof}

In \Cref{thm:paradigms}~(i) and (ii) below, we also admit generators $\A \subseteq \R^m$ that are closed but unbounded.
For such generators, $\A + K$ need not be closed and the following lemma excludes this by a compact set $M$ that bounds $\A$ from below with respect to $K$, e.g., $M := f(S)$ for $\A \subseteq \mathcal{P}$.
\begin{lemma}
    \label{lem:closed generator}
    Let $M \subseteq \R^m$ be nonempty and compact and let $\A \subseteq M + K$ be nonempty and closed.
    Then $\A + K$ is a closed upper set with $\inner(\A + K) \neq \R^m$.
    This applies in particular to every nonempty and closed $\A \subseteq \mathcal{P}$, for which in addition $\A + K \subseteq \mathcal{P}$ holds.
\end{lemma}
\begin{proof}
    Let $(a^k)_\N \subseteq \A$ and $(c^k)_\N \subseteq K$ with $a^k + c^k \to y$, and write $a^k = b^k + g^k$ with $b^k \in M$ and $g^k \in K$ for all $k \in \N$.
    The sequence $(a^k + c^k)_\N$ is bounded and $M$ is compact, so the points $g^k + c^k = (a^k + c^k) - b^k$ are contained in a bounded set whose closure $D$ is compact, and $(g^k)_\N \subseteq K \cap (D - K)$, which is compact by \eqref{eq:compact intersection}.
    Hence $(a^k)_\N$ is bounded, and has a subsequence $(a^{k_j})_{j \in \N}$ that converges to some $a \in \A$, since $\A$ is closed.
    Further, $c^{k_j} \to y - a \in K$ because $K$ is closed, so that $y \in \A + K$.
    Thus, $\A + K$ is closed, and it is an upper set by construction.
    Moreover $\A + K \subseteq M + K$, and $M + K \neq \R^m$, so $\inner(\A + K) \neq \R^m$.
    The final claim follows with $M := f(S)$.
\end{proof}

While \Cref{lem:presentation}~(ii) and (iii) together yield an approximation certificate, see (iv), \Cref{lem:presentation}~(i) can be extended to one as follows.
\begin{lemma}
    \label{lem:attainable certificate}
    Let $\mathcal{I}$ be a nonempty closed upper set with $\mathcal{I} \subseteq \mathcal{P}$ and $\inner(\mathcal{I}) \neq \R^m$, and let $\mathcal{O}$ be a closed upper set with $\mathcal{P} \subseteq \mathcal{O}$.
    Then $(\mathcal{I},\mathcal{O})$ is an attainable approximation certificate, and $\mathcal{I} \subseteq \mathcal{O}$.
\end{lemma}
\begin{proof}
    We only need to show that $\nd \cap \inner(\mathcal{I}) = \emptyset$, and since $\inner(\mathcal{I}) \subseteq \inner(\mathcal{P})$ it suffices to show $\nd \cap \inner(\mathcal{P}) = \emptyset$.
    Let $y \in \inner(\mathcal{P})$.
    Then $y - \varepsilon d \in \mathcal{P} = f(S) + K$ for some $\varepsilon > 0$.
    Hence, there exists $x \in S$ with $f(x) \leq_K y - \varepsilon d <_K y$, where the second relation uses $\varepsilon d \in \inner(K)$, and thus $y \notin \nd$.
\end{proof}

Given that general framework of approximation certificates and their generators, we can now show that a broad class of approximation algorithms indeed produces such certificates.
More precisely, we consider four techniques: finite representations (possibly with an a priori guarantee), enclosures in the sense of \Cref{def:enclosure}, the polyhedral sandwiching methods of convex multi-objective optimization, and multi-objective branch-and-bound methods.
For the latter, we fix neither a problem class nor a branching or bounding rule.
Nonetheless, we primarily think of branch-and-bound methods for (mixed-integer or continuous) nonlinear optimization problems, see also our motivation in \Cref{section:introduction}.
\begin{theorem}
    \label{thm:paradigms}
    Let $B = \enc(L^\prime,U^\prime)$ satisfy \Cref{ass:initialization of B}.
    In each of the following five situations, the stated pair $\mathcal{C} = (\mathcal{I},\mathcal{O})$ is an approximation certificate with the corresponding coverage region and attainability.
    \begin{enumerate}
        \item Let $\A \subseteq \mathcal{P}$ be nonempty and closed.
              Then $\mathcal{C} = (\A + K,\ L^\prime + K)$ is an attainable certificate with $\mathcal{I} \subseteq \mathcal{O}$ and $X(\mathcal{C})=(L^\prime + K) \setminus \inner(\A + K)$.
              If in addition $\A \subseteq \inner(B)$ is finite and stable with a local upper bound set $U(\A)$, then $X(\mathcal{C}) \cap \inner(B) = \enc(L^\prime, U(\A)) \cap \inner(B)$.
        \item Let $\A \subseteq \mathcal{P}$ be nonempty and closed and $\varepsilon \geq 0$ such that $\nd \subseteq (\A - \varepsilon d) + K$, i.e., $\A$ is an $\varepsilon$-approximation of $\nd$ as in \Cref{def:epsilon approximation}.
              Then $\mathcal{C} = (\A + K,\ (\A - \varepsilon d) + K)$ is an attainable certificate with $\mathcal{I} \subseteq \mathcal{O}$ and $X(\mathcal{C}) = ((\A - \varepsilon d) + K) \setminus \inner(\A + K)$.
        \item Let $L, U \subseteq \R^m$ be nonempty, compact, and matched bound sets for $\nd$ as in \Cref{def:enclosure}.
              Then $\mathcal{C} = (\R^m \setminus \inner(U - K),\ L + K)$ is a certificate with $X(\mathcal{C}) = \enc(L,U)$, and it is in general not attainable.
        \item Let $(P_{\mathrm{in}}, P_{\mathrm{out}})$ be a pair of nonempty closed upper sets with $P_{\mathrm{in}} \subseteq \mathcal{P} \subseteq P_{\mathrm{out}}$.
              Then $\mathcal{C} = (P_{\mathrm{in}}, P_{\mathrm{out}})$ is an attainable certificate with $\mathcal{I} \subseteq \mathcal{O}$ and $X(\mathcal{C}) = P_{\mathrm{out}} \setminus \inner(P_{\mathrm{in}})$.
        \item Let $\A \subseteq \mathcal{P}$ be a nonempty finite incumbent set and let $L_1,\ldots,L_k \subseteq \R^m$ be nonempty compact lower bound sets of the non-fathomed nodes of a branch-and-bound method, and assume the fathoming invariant
              \begin{equation}
                  \label{eq:fathoming invariant}
                  \mathcal{P} \; \subseteq \; \Big( \bigcup_{j \in [k]} (L_j + K) \Big) \cup (\A + K) \; =: \; \mathcal{O}.
              \end{equation}
              Then $\mathcal{C} = (\A + K, \mathcal{O})$ is an attainable certificate with $\mathcal{I} \subseteq \mathcal{O}$ and $X(\mathcal{C}) = \mathcal{O} \setminus \inner(\A + K)$.
    \end{enumerate}
\end{theorem}
\begin{proof}
    The first part for (i) follows from \Cref{lem:closed generator} applied to $\A$, from \Cref{lem:presentation}~(ii) applied to the nonempty and compact set $L^\prime$, and from \Cref{lem:attainable certificate}.
    Now let $\A \subseteq \inner(B)$ be finite and stable with a local upper bound set $U(\A)$.
    Then $\A + K$ and $\R^m \setminus \inner(U(\A) - K)$ agree on $\inner(B)$ by \Cref{cor:local upper bounds present}, and so do their interiors.
    The set $U(\A)$ is nonempty and compact by \Cref{ass:local bound sets} and \Cref{lem:local upper bounds valid}, so applying \Cref{lem:presentation}~(iii) to it gives
    \begin{equation*}
        X(\mathcal{C}) \cap \inner(B) = (L^\prime + K) \cap \big(U(\A) - K\big) \cap \inner(B) = \enc(L^\prime,U(\A)) \cap \inner(B).
    \end{equation*}
    For (ii), \Cref{lem:closed generator} applies to $\A$ and, with $M := f(S) - \varepsilon d$, also to the closed set $\A - \varepsilon d \subseteq \mathcal{P} - \varepsilon d = (f(S) - \varepsilon d) + K$.
    Moreover $\mathcal{P} \subseteq (\A - \varepsilon d) + K$ holds by the $\varepsilon$-approximation property together with $\mathcal{P} = \nd + K$, so \Cref{lem:attainable certificate} applies, and $\mathcal{I} \subseteq \mathcal{O}$ holds since $\varepsilon \geq 0$.

    The certificate in (iii) is exactly \Cref{lem:presentation}~(ii) to (iv) and we only need to prove the attainability statement.
    For a counterexample of attainability, take a problem with $\nd = \{0\}$, so that $\mathcal{P} = K$, together with $L := U := \{0\}$.
    Since $K$ is pointed, there exists some $\lambda$ in the interior of the dual cone $K^+ := \set{\lambda \in \R^m}{\lambda^\top k \geq 0 \text{ for all } k \in K}$ and some $y \in \R^m \setminus \{0\}$ with $\lambda^\top y = 0$.
    Then $y \notin K$ and $y \notin -K$,
    and in particular $y \notin -\inner(K) = \inner(U - K)$, so $y \in \mathcal{I}$, while $y \notin K = \mathcal{P}$.

    The claims (iv) and (v) follow immediately from \Cref{lem:attainable certificate}.

\end{proof}
There are two observations here worth mentioning.
First, consider (iv) which is related to sandwiching methods.
Usually the pair $(P_{\mathrm{in}},P_{\mathrm{out}})$ maintained by these methods consists of two polyhedra.
However, none of the results above uses convexity or polyhedrality of the two sets, so the theory covers nonconvex inner and outer approximation schemes as well.
Neither do they require the natural ordering cone, matching the sandwiching literature which is usually formulated for a general ordering cone, see \citep{Benson1998,Loehne2014}.
We also point out that considering only the vertex sets of the two polyhedra as bound sets does in general not give a valid certificate.

Second, statement (iii) for enclosures is the only one of the five where the approximation certificate is, in general, not attainable.
We remark that this is mainly due to the fact that we consider arbitrary upper bound sets here.
In case the upper bound set is a local upper bound set $U(\A)$ of a finite and stable set $\A \subseteq \mathcal{P} \cap \inner(B)$, the excluded region agrees with $\A + K \subseteq \mathcal{P}$ on $\inner(B)$ by \Cref{cor:local upper bounds present}, so that attainability holds relative to the area of interest.
In particular, the main difference between (i) and (iii) in this setting is that an attainable set itself does not yield any refinement beyond the trivial lower bound set $L^\prime$, while enclosures in general do.

So far, we have considered generators and approximation certificates to derive a coverage of the nondominated set.
The next result shows that the coverage region of a certificate actually determines the certificate itself.
In other words, the coverage region is a complete representation of the information contained in the approximation certificate.
In particular, all certificates of \Cref{thm:paradigms} satisfy the assumptions of the following theorem, so they are all determined by their coverage region.
\begin{theorem}
    \label{thm:region determines certificate}
    Let $\mathcal{C} = (\mathcal{I},\mathcal{O})$ be a pair of closed upper sets with $\mathcal{I} \neq \emptyset, \inner(\mathcal{I}) \neq \R^m$ and $\mathcal{O} \neq \emptyset$, and let $X := \mathcal{O} \setminus \inner(\mathcal{I})$.
    Assume that one of the following two conditions holds:
    \begin{enumerate}
        \item It holds that $\mathcal{I} \subseteq \mathcal{O}$.
        \item The pair $(\mathcal{I},\mathcal{O})$ is presented as in \Cref{lem:presentation}~(ii) and (iii) by nonempty, compact, and matched bound sets $L$ and $U$ for $\nd$ as in \Cref{def:enclosure}.
    \end{enumerate}
    Then it holds that
    \begin{equation}
        \label{eq:region correspondence}
        \mathcal{O} = X + K \qquad \text{and} \qquad \R^m \setminus \inner(\mathcal{I}) = X - K,
    \end{equation}
    and consequently $\mathcal{I} = \cl(\R^m \setminus (X - K))$, so the pair is determined by $X$.
\end{theorem}
\begin{proof}
    The reverse inclusions $\supseteq$ of \eqref{eq:region correspondence} always hold by \Cref{lem:certificate region}~(i), hence only the opposite direction needs to be shown.
    Throughout we use that along the direction $d$ the cone $K$ eventually absorbs every vector, i.e., that for every $v \in \R^m$ there exists $t_v \geq 0$ with
    \begin{equation}
        \label{eq:absorbing direction}
        v + td \in K \qquad \text{for all } t \geq t_v.
    \end{equation}

    First, assume that condition (i) holds and let $z \in \mathcal{O}$.
    If $z \notin \inner(\mathcal{I})$, then $z \in X$.
    Otherwise, define $T := \set{t \geq 0}{z - td \in \mathcal{I}}$.
    Then $0 \in T$ and $T$ is closed because $\mathcal{I}$ is closed.
    It is also bounded, since an unbounded $T$ would give $\mathcal{I} \supseteq \bigcup_{t \in T} (z - td + K) = \R^m$, where the last equality holds due to \eqref{eq:absorbing direction}.
    This contradicts $\inner(\mathcal{I}) \neq \R^m$.
    Hence, there exists a finite $t^\ast := \max\, T$, and $x := z - t^\ast d \in \mathcal{I}$ satisfies $x \notin \inner(\mathcal{I})$.
    From $x \in \mathcal{I} \subseteq \mathcal{O}$ we obtain $x \in X$ with $x \leq_K z$, so $z \in X + K$.

    Still under (i), let $z \notin \inner(\mathcal{I})$ and define $T^\prime := \set{t \geq 0}{z + td \in \mathcal{O}}$.
    For $o \in \mathcal{O}$, property \eqref{eq:absorbing direction} applied to $v := z - o$ yields some $t \geq 0$ with $z + td - o \in K$, that is $o \leq_K z + td$, and hence $z + td \in \mathcal{O}$, so $T^\prime \neq \emptyset$.
    In particular, there exists $\hat{t} \geq 0$ such that $\hat{t} = \min \, T^\prime$, and $x := z + \hat{t} d \in \mathcal{O}$.
    If $\hat{t}= 0$, then $x = z \in \mathcal{O} \setminus \inner(\mathcal{I}) = X$.
    If $\hat{t} > 0$, then $z + td \notin \mathcal{O}$ for all $t \in [0,\hat{t})$, so $x \in \partial \mathcal{O}$.
    Since $\mathcal{I} \subseteq \mathcal{O}$ implies $\inner(\mathcal{I}) \subseteq \inner(\mathcal{O})$, this yields $z \leq_K x \in \mathcal{O} \setminus \inner(\mathcal{I}) = X$, so $z \in X - K$.

    Now assume that condition (ii) holds, so that $X = \enc(L,U)$ by \Cref{lem:presentation}~(iv).
    Let $z \in \mathcal{O} = L + K$ and choose $l \in L$ with $l \leq_K z$.
    Matching gives $l \in \enc(L,U) = X$, hence $z \in X + K$.
    Let $z \in \R^m \setminus \inner(\mathcal{I}) = U - K$ (by \Cref{lem:presentation}~(iii)), and choose $u \in U$ with $z \leq_K u$.
    Matching gives $u \in X$, hence $z \in X - K$.
\end{proof}

One of the main goals of this paper is to provide a framework for comparing different approximation algorithms and techniques for the nondominated set of \eqref{op:MOP}.
Given their common representation by approximation certificates, we can now compare them in a natural way by comparing their approximation certificates.
For this, we introduce a partial refinement order on approximation certificates.
It essentially states that one certificate is better than the other if it excludes more and admits less of the criterion space to be considered as potentially containing nondominated points.
\begin{definition}
    \label{def:refinement order}
    For approximation certificates $\mathcal{C}_1 = (\mathcal{I}_1,\mathcal{O}_1)$ and $\mathcal{C}_2 = (\mathcal{I}_2,\mathcal{O}_2)$, we write $\mathcal{C}_1 \preceq \mathcal{C}_2$, and say that $\mathcal{C}_1$ refines $\mathcal{C}_2$, if
    \begin{equation*}
        \mathcal{I}_1 \supseteq \mathcal{I}_2 \qquad \text{and} \qquad \mathcal{O}_1 \subseteq \mathcal{O}_2.
    \end{equation*}
\end{definition}
Reflexivity, transitivity and antisymmetry are immediate, since $\preceq$ is the conjunction of two set inclusions, so $\preceq$ is a partial order on the approximation certificates of \eqref{op:MOP}.
We remark that improvement with respect to the refinement order is rather restrictive, since it only compares certificates of which one is at least as good as the other everywhere in the criterion space.
That is usually given for consecutive iterates of an approximation algorithm as long as incumbents are only added and lower bound sets are only tightened, see \Cref{fig:certificate}.
Certificates of different algorithms (or even the same algorithm for slightly different initializations) are in general incomparable.
In that case, improvements are measured by the quality measures of \Cref{def:certificate functional} below, which we only require to respect the refinement order.

Under the assumptions of \Cref{thm:region determines certificate} the refinement order is equivalent to inclusion of the coverage regions induced by the corresponding approximation certificates.
\begin{corollary}
    \label{cor:order and region}
    Let $\mathcal{C}_1$ and $\mathcal{C}_2$ be approximation certificates with associated coverage regions $X_1$ and $X_2$.
    \begin{enumerate}
        \item If $\mathcal{C}_1 \preceq \mathcal{C}_2$, then $X_1 \subseteq X_2$.
        \item If $\mathcal{C}_1$ satisfies \eqref{eq:region correspondence} and $X_1 \subseteq X_2$, then $\mathcal{C}_1 \preceq \mathcal{C}_2$.
    \end{enumerate}
    In particular, for both certificates satisfying \eqref{eq:region correspondence}, $\mathcal{C}_1 \preceq \mathcal{C}_2$ holds if and only if $X_1 \subseteq X_2$.
\end{corollary}
\begin{proof}
    From $\mathcal{I}_1 \supseteq \mathcal{I}_2$ it follows that $\inner(\mathcal{I}_1) \supseteq \inner(\mathcal{I}_2)$, which finally yields (i) as $X_1 = \mathcal{O}_1 \setminus \inner(\mathcal{I}_1) \subseteq \mathcal{O}_2 \setminus \inner(\mathcal{I}_2) = X_2$.

    Now assume that $\mathcal{C}_1$ satisfies \eqref{eq:region correspondence}.
    Then together with applying \Cref{lem:certificate region}~(i)
    \begin{align*}
        \mathcal{O}_1                        & = X_1 + K \subseteq X_2 + K \subseteq \mathcal{O}_2,                        \\
        \R^m \setminus \inner(\mathcal{I}_1) & = X_1 - K \subseteq X_2 - K \subseteq \R^m \setminus \inner(\mathcal{I}_2).
    \end{align*}
    In particular, the latter implies $\inner(\mathcal{I}_2) \subseteq \inner(\mathcal{I}_1)$, and considering the closures and using \Cref{lem:regular closed} we obtain $\mathcal{I}_2 \subseteq \mathcal{I}_1$, which proves (ii).

\end{proof}

Consequently, this general refinement concept covers the refinement concepts that are already known in the literature, such as the weak dominance relation of \citep{Zitzler2003} for approximation sets and the inclusion of coverages for sandwiching methods.
\begin{corollary}
    \label{cor:order restrictions}
    Let $\mathcal{C}_1$ and $\mathcal{C}_2$ be approximation certificates for \eqref{op:MOP}.
    \begin{enumerate}
        \item If $\mathcal{C}_1$ and $\mathcal{C}_2$ are the certificates of \Cref{thm:paradigms}~(iv) for two sandwiches, then $\mathcal{C}_1 \preceq \mathcal{C}_2$ holds if and only if $P^1_{\mathrm{in}} \supseteq P^2_{\mathrm{in}}$ and $P^1_{\mathrm{out}} \subseteq P^2_{\mathrm{out}}$.
        \item If $\mathcal{C}_1$ and $\mathcal{C}_2$ are the certificates of \Cref{thm:paradigms}~(i) for nonempty compact stable sets $\A_1, \A_2 \subseteq \mathcal{P}$, so that $\mathcal{O}_1 = \mathcal{O}_2 = L^\prime + K$, then
              \begin{equation*}
                  \mathcal{C}_1 \preceq \mathcal{C}_2 \iff \A_2 \subseteq \A_1 + K \iff \A_1 \trianglerighteq \A_2,
              \end{equation*}
              where $\trianglerighteq$ denotes the relation ``$\A_1$ weakly dominates $\A_2$'' of \citep{Zitzler2003} generalized from the natural to an arbitrary ordering cone $K$.
    \end{enumerate}
\end{corollary}
\begin{proof}
    The sandwiching result (i) follows immediately from \Cref{def:refinement order} and \Cref{thm:paradigms}~(iv).
    For (ii), the condition $\mathcal{C}_1 \preceq \mathcal{C}_2$ reads $\A_1 + K \supseteq \A_2 + K$, since $\mathcal{O}_1 = \mathcal{O}_2$ is fixed.
    This is equivalent to $\A_2 \subseteq \A_1 + K$ because $\A_2 + K$ is the smallest upper set containing $\A_2$.
    The latter implies that every $z \in \A_2$ satisfies $z^\prime \leq_K z$ for some $z^\prime \in \A_1$, which for $K = \R^m_+$ is the definition of $\A_1 \trianglerighteq \A_2$, i.e.\ ``$\A_1$ weakly dominates $\A_2$'', of \citep{Zitzler2003}, and which we take as its definition for a general ordering cone.
\end{proof}

As discussed earlier, certificates that are not comparable by refinement order can still be compared by the more general concept of quality measures.
\begin{definition}
    \label{def:certificate functional}
    A quality measure is a map $Q$ that assigns a value in $[-\infty,+\infty]$ to each approximation certificate of \eqref{op:MOP}.
    It is called refinement-monotone if $\mathcal{C}_1 \preceq \mathcal{C}_2$ implies $Q(\mathcal{C}_1) \leq Q(\mathcal{C}_2)$.
\end{definition}
Hence, refinement-monotone quality measures respect the partial order on approximation certificates, and they can be used to compare certificates that are not comparable by refinement.

We remark that \Cref{def:certificate functional} assumes a quality measure $Q$ to be minimized, i.e., smaller values represent better quality of the approximation certificate.
While this is the case for most quality measures in the literature, there are also some that are to be maximized, e.g., the hypervolume indicator, but still can be expressed in the form of \Cref{def:certificate functional} by taking the negative of the measure.

In the following two sections we will investigate two types of quality measures in more detail: gap-type measures and volume-type measures.
We will show that several existing quality measures in the literature are in fact special cases of quality measures that can be defined for arbitrary approximation certificates, and how they are related to each other.
For a note on quality concepts from the literature which are, in general, not refinement-monotone, we refer to \Cref{ex:boundary}.

\section{Gap-type quality measures}
\label{section:gap measures}
In the literature on approximation methods for multi-objective optimization problems, several measures have been proposed to quantify the quality of a given approximation.
A large share of these measures are gap-type measures, which quantify the distance of the approximation set to some reference set, e.g., the true nondominated set.
In this section, we show that most of them are instances of a single measure, which we call the directed gap, and that the directed gap of a certificate is the width of its coverage region, see \Cref{thm:width equals gap}.
This makes the gap-type measures of different approximation methods comparable, see \Cref{cor:direction constants} and \Cref{thm:width bounds epsilon indicator chain}.
\begin{definition}
    \label{def:directed gap}
    For nonempty $A, Z \subseteq \R^m$ and a direction $d \in \inner(K)$, the directed gap of $A$ measured from $Z$ is
    \begin{equation*}
        \delta_d(A \mid Z) := \inf \set{\varepsilon \geq 0}{Z + \varepsilon d \subseteq A}.
    \end{equation*}
\end{definition}
In other words, with the convention $\inf \emptyset := +\infty$, the directed gap $\delta_d(A \mid Z)$ is the smallest step length along $d$ to move $Z$ such that it becomes a subset of $A$.
The directed gap unifies several quality measures from the literature, for instance the following ones:
\begin{itemize}
    \item the approximation error of \citep[Section~3.4]{Bokrantz2013}, which is the case $d = e$ for the two polyhedra of \Cref{thm:paradigms}~(iv),
    \item the finite $\varepsilon$-infimizer condition of \citep[Definition~3.3]{Loehne2014}, which measures along a fixed direction $c \in \inner(K)$ against the upper image,
    \item the $\alpha$-measure of \citep[Definition~12]{Rennen2011}, which measures along a user-chosen direction vector, with $\alpha$ corresponding to the scalar $\varepsilon$ of \Cref{def:directed gap},
    \item the (additive) epsilon indicator of \citep{Diessel2021,Lammel2025}, again with $d = e$.
\end{itemize}
Each of these sources measures either against an outer approximation, which is computable, or against the (unknown) upper image $\mathcal{P}$.
In \Cref{thm:monotonicity directed gap} we will show that the first bounds the second.
To evaluate the directed gap and to relate it to the width, we reduce the inclusion $Z + \varepsilon d \subseteq A$ to one ray per point $z \in Z$, i.e., to the step length $\tau_d(z)$ after which the ray $z + td$, $t \geq 0$ hits $A$.
For $A = \mathcal{P}$ this step length is the optimal value of $\min \set{t \geq 0}{f(x) \leq_K z + td,\ x \in S}$, which is a Pascoletti--Serafini scalarization \citep{Pascoletti1984} and is used in \citep{Loehne2014} to evaluate the directed gap at the vertices of an outer approximation.
For $K = \R^m_+$ and $d = e$, its optimal value is $\max\{0, \min_{x \in S} \max_{i \in [m]} (f_i(x) - z_i)\}$, i.e., the optimal value of a Tchebycheff-type scalarization with reference point $z$.
\begin{lemma}
    \label{lem:ray structure}
    Let $A \subseteq \R^m$ be a nonempty closed upper set, $z \in \R^m$, and $d \in \inner(K)$.
    Further, define $\tau_d(z) := \inf \set{t \geq 0}{z + td \in A}$.
    \begin{enumerate}
        \item $\set{t \geq 0}{z + td \in A} = [\tau_d(z), \infty)$, which is empty if and only if $\tau_d(z) = \infty$.
        \item If $z \notin \inner(A)$, then $\set{t \geq 0}{z + td \in \inner(A)} = (\tau_d(z), \infty)$.
        \item For nonempty $Z \subseteq \R^m$, $\delta_d(A \mid Z) = \sup_{z \in Z} \tau_d(z)$.
    \end{enumerate}
\end{lemma}
\begin{proof}
    First, observe that for $x \in A$ and $v \in \inner(K)$ we have $x + v \in \inner(A)$.
    In fact, choosing $\eta > 0$ with $v + \ball_\eta \subseteq K$, where $\ball_\eta$ denotes the norm ball with respect to $\norm{\cdot}_\infty$ of radius $\eta$, gives $x + v + \ball_\eta \subseteq x + K \subseteq A$, since $A$ is an upper set.

    If $z + td \in A$ and $t' > t$, then $z + t'd = (z + td) + (t' - t)d \in A + \inner(K) \subseteq \inner(A) \subseteq A$.
    So the set defining $\tau_d(z)$ is a subinterval of $[0,\infty)$, and it is closed since $A$ is closed.
    Hence it equals $[\tau_d(z), \infty)$, which proves (i).

    Let $z \notin \inner(A)$.
    By the same argument, every $t > \tau_d(z)$ gives $z + td \in \inner(A)$.
    If $z + \tau_d(z) d \in \inner(A)$ with $\tau_d(z) > 0$, then $z + (\tau_d(z) - \eta)d \in A$ for sufficiently small $\eta > 0$, contradicting the definition of $\tau_d(z)$ as the infimum.
    If $\tau_d(z) = 0$, then $z + \tau_d(z) d = z \notin \inner(A)$.
    Hence, $\tau_d(z) \notin \set{t \geq 0}{z + td \in \inner(A)} = (\tau_d(z), \infty)$, which proves (ii).

    Finally, $Z + \varepsilon d \subseteq A$ holds if and only if $\varepsilon \geq \tau_d(z)$ for all $z \in Z$ by (i), so the infimal feasible $\varepsilon$, i.e., $\delta_d(A \mid Z)$, equals $\sup_{z \in Z} \tau_d(z)$, which proves (iii).
\end{proof}

By \Cref{def:approximation certificate}, each approximation certificate $\mathcal{C} = (\mathcal{I},\mathcal{O})$ has an associated coverage region $X := \mathcal{O} \setminus \inner(\mathcal{I})$.
Hence, instead of evaluating the approximation quality based on the certificate, one should be able to do so based on the coverage region as well.
In fact, the width $w(X)$ is exactly the directed gap of the approximation certificate.
\begin{theorem}
    \label{thm:width equals gap}
    Let $\mathcal{I}, \mathcal{O}$ be nonempty upper sets with $\mathcal{I}$ closed, and let $X := \mathcal{O} \setminus \inner(\mathcal{I})$ be nonempty.
    Then it holds that
    \begin{equation*}
        w(X) = w_d(X) = \delta_d(\mathcal{I} \mid \mathcal{O}).
    \end{equation*}
\end{theorem}
\begin{proof}
    Write $\tau := \tau_d$ as in \Cref{lem:ray structure} with $A = \mathcal{I}$.
    A pair $(z,t)$ with $t \geq 0$ is feasible for \eqref{eq:region width} with respect to $X$ if and only if $z, z + td \in X$.
    That is equivalent to $z \in \mathcal{O}$ (which already gives $z + td \in \mathcal{O}$ since $\mathcal{O}$ is an upper set), $z \notin \inner(\mathcal{I})$, and $z + td \notin \inner(\mathcal{I})$.
    For $z \notin \inner(\mathcal{I})$, \Cref{lem:ray structure}~(ii) shows that the latter pair of conditions is equivalent to $t \leq \tau(z)$.
    Hence, every feasible pair satisfies $z \in X$ and $t \leq \tau(z)$, and conversely every $z \in X$ with $t \leq \tau(z)$ is feasible, so
    \begin{equation*}
        w(X) = \sup_{z \in X} \tau(z) = \sup_{z \in \mathcal{O}} \tau(z),
    \end{equation*}
    where the second equality holds because the points $z \in \mathcal{O} \cap \inner(\mathcal{I})$ yield $\tau(z) = 0$ and $\sup_{z \in X} \tau(z) \geq 0$ since $X \neq \emptyset$.
    By \Cref{lem:ray structure}~(iii), $\sup_{z \in \mathcal{O}} \tau(z) = \delta_d(\mathcal{I} \mid \mathcal{O})$.
\end{proof}
We remark that for the truncation to an area of interest $B$ it still holds that $w(X \cap B) \leq \delta_d(\mathcal{I} \mid \mathcal{O})$.
What is more, this theorem implies that all of the ``classical'' approximation methods considered in \Cref{thm:paradigms} can be evaluated by the same quality measure, namely the width of their associated coverage $X$.
Finally, it is worth noting that the directed gap is a one-sided Hausdorff distance, and that for $\mathcal{I} \subseteq \mathcal{O}$ the width is the Hausdorff distance of the two regions.

As pointed out after \Cref{def:directed gap}, the various instances of the directed gap measures from the literature mostly differ in the direction they measure along and the used reference set.
To compare these measures, one can relate them by a constant that depends only on these directions and the cone $K$.
\begin{lemma}
    \label{lem:cone constant}
    Let $a,b \in \inner(K)$ and define $\kappa_K(a \mid b) := \min \set{s \geq 0}{sa - b \in K}$.
    Then $\kappa_K(a \mid b)$ is finite, attained and positive, and for every nonempty upper set $A \subseteq \R^m$ and every nonempty $Z \subseteq \R^m$ it holds that
    \begin{equation*}
        \delta_a(A \mid Z) \leq \kappa_K(a \mid b) \, \delta_b(A \mid Z).
    \end{equation*}
\end{lemma}
\begin{proof}
    We first prove finiteness. Since $a \in \inner(K)$ gives $a - b/s \in K$ for all sufficiently large $s \geq 0$, the set $\set{s \geq 0}{sa - b \in K}$ is nonempty.
    It is closed since $K$ is closed, so the minimum is attained.
    For positivity, assume $\kappa_K(a \mid b) = 0$.
    This would imply $-b \in K$, which contradicts $K$ being a pointed cone.

    To prove the inequality, we define $\delta_b := \delta_b(A \mid Z)$ and $s := \kappa_K(a \mid b)$.
    If $\delta_b = \infty$ there is nothing to prove, since $s > 0$.
    Hence, assume $\delta_b < \infty$ and let $\varepsilon > \delta_b$.
    The set $\set{t \geq 0}{Z + tb \subseteq A}$ is an upper set, because $Z + t^\prime b = (Z + tb) + (t^\prime - t)b \subseteq A + K \subseteq A$ for $t^\prime \geq t$, using $b \in K$ and that $A$ is an upper set.
    Hence $Z + \varepsilon b \subseteq A$, and for $z \in Z$,
    \begin{equation*}
        z + s\varepsilon a = (z + \varepsilon b) + \varepsilon(sa - b) \in A + K \subseteq A.
    \end{equation*}
    So $\delta_a(A \mid Z) \leq s\varepsilon$, and letting $\varepsilon \downarrow \delta_b$ yields $\delta_a(A \mid Z) \leq \kappa_K(a \mid b) \, \delta_b(A \mid Z)$.
\end{proof}

In practice, the quantity a method wants to control is the directed gap $\delta_d(\mathcal{I} \mid \mathcal{P})$ against the unknown upper image for some fixed choice of $d$.
The quantity it can compute is usually $\delta_d(\mathcal{I} \mid \mathcal{O})$ against its own admitted region, and the latter is indeed an upper bound for the first one.

\pagebreak
\begin{theorem}
    \label{thm:monotonicity directed gap}
    Let $\mathcal{C}_1 \preceq \mathcal{C}_2$ be approximation certificates with coverage regions $X_1$ and $X_2$, and let $d \in \inner(K)$.
    Then it holds that
    \begin{enumerate}
        \item $\delta_d(\mathcal{I}_1 \mid \mathcal{O}_1) \leq \delta_d(\mathcal{I}_2 \mid \mathcal{O}_2)$, and in particular $w(X_1) \leq w(X_2)$,
        \item $\delta_d(\mathcal{I}_1 \mid \mathcal{P}) \leq \delta_d(\mathcal{I}_2 \mid \mathcal{P})$, and $\delta_d(\mathcal{I} \mid \mathcal{P}) \leq \delta_d(\mathcal{I} \mid \mathcal{O})$ for every certificate $(\mathcal{I},\mathcal{O})$.
    \end{enumerate}
\end{theorem}
\begin{proof}
    We start by proving (i). By \Cref{lem:ray structure}~(iii) we have $\delta_d(\mathcal{I} \mid \mathcal{O}) = \sup_{z \in \mathcal{O}} \tau^\mathcal{I}_d(z)$ with $\tau^\mathcal{I}_d(z) := \inf\set{t \geq 0}{z + td \in \mathcal{I}}$.
    From $\mathcal{I}_1 \supseteq \mathcal{I}_2$ we get $\tau^{\mathcal{I}_1}_d(z) \leq \tau^{\mathcal{I}_2}_d(z)$ for every $z$, and together with $\mathcal{O}_1 \subseteq \mathcal{O}_2$ we obtain $\delta_d(\mathcal{I}_1 \mid \mathcal{O}_1) \leq \delta_d(\mathcal{I}_2 \mid \mathcal{O}_2)$.
    The width statement follows from $X_1 \subseteq X_2$ and \eqref{eq:region width}, using \Cref{cor:order and region}~(i).

    For statement (ii), the first claim is analogous to (i) with the common set $\mathcal{P}$, and the second follows from $\mathcal{P} \subseteq \mathcal{O}$ with monotonicity of the supremum.
\end{proof}

Another quality measure that is commonly used for (finite) representations of the nondominated set is the additive $\varepsilon$-indicator, see Zitzler et al.\ \citep{Zitzler2003}.
We state the indicator here in its generalized form with respect to $d \in \inner(K)$, which is a natural extension of the original definition for $K = \R^m_+$ and $d = e$.
\begin{definition}
    \label{def:epsilon indicator}
    Let $\A \subseteq \R^m$ be a nonempty approximation of the nondominated set $\nd$ of \eqref{op:MOP}, let $R \subseteq \R^m$ be a nonempty reference set, and let $d \in \inner(K)$.
    Then the (directed) $\varepsilon$-indicator given $\A$, $R$ and $d$ is
    \begin{equation*}
        I_\varepsilon^d(\A,R) := \inf \set{\varepsilon \in \R}{\forall r \in R \; \exists a \in \A \colon a \leq_K r + \varepsilon d}.
    \end{equation*}
    We abbreviate $I_\varepsilon(\A,R) := I_\varepsilon^{d}(\A,R)$ and call it the additive $\varepsilon$-indicator given $\A$ and $R$.
\end{definition}

Throughout we mostly consider $R = \nd$, so that the indicator measures against the nondominated set of \eqref{op:MOP}, and sets $\A \subseteq \mathcal{P}$.
The $\varepsilon$-indicator is an instance of the directed gap up to the restriction $\varepsilon \geq 0$, and we have
\begin{equation}
    \label{eq:indicator gap}
    \hat I^d(\A,R) := \max\{I_\varepsilon^d(\A,R),\,0\} = \delta_d(\A + K \mid R).
\end{equation}
We point out that $\varepsilon < 0$ is never feasible in \Cref{def:epsilon indicator} for $\A \subseteq \mathcal{P}$ and $R = \nd$.
Otherwise, for $\bar y \in \nd$ there would be $a \in \A$ with $a \leq_K \bar y + \varepsilon d <_K \bar y$, and $a \in \mathcal{P} = \nd + K$ would supply $\tilde y \in \nd$ with $\tilde y \leq_K a <_K \bar y$, contradicting $\bar y \in \nd$.
Hence, in that setting it is $I_\varepsilon^d(\A,\nd) \geq 0$ and we can omit the maximum in \eqref{eq:indicator gap}.
Moreover $\delta_d(\A + K \mid \nd) = \delta_d(\A + K \mid \mathcal{P})$ by \Cref{lem:external stability}.

Further, we remark that Zitzler et al.\ \citep{Zitzler2003} define the $\varepsilon$-indicator primarily in its multiplicative form $I_\varepsilon^\times(\A,R) := \inf \set{\varepsilon > 0}{\forall r \in R \; \exists a \in \A \colon a \leq \varepsilon r}$ for positive objective values (i.e., $\A, R \subseteq \inner(\R^m_+)$), and both forms are present across the literature, see \citep{Audet2021,Li2019}.
For $K = \R^m_+$, $d = e$ and $f(S) \subseteq \inner(\R^m_+)$, the componentwise logarithm is an order isomorphism of $\inner(\R^m_+)$ onto $\R^m$, and $a \leq \varepsilon r$ holds if and only if $\log(a) \leq \log(r) + \log(\varepsilon) e$, so that $I_\varepsilon^\times(\A,R) = \exp\big(I_\varepsilon(\log(\A),\log(R))\big)$ for all nonempty $\A,R \subseteq \inner(\R^m_+)$.
Hence, the results of this section hold for the multiplicative $\varepsilon$-indicator if they are applied to the problem with the objective functions $\log(f_i)$, $i \in [m]$, and to the componentwise logarithms of all sets involved, given these are subsets of $\inner(\R^m_+)$.

Since to the best of our knowledge it has not been proven in the literature so far, we briefly want to record the relationship of the (additive) $\varepsilon$-indicator and the property of being an $\varepsilon$-approximation.
\begin{lemma}
    \label{lem:approximation indicator equivalence}
    Let $\A \subseteq \R^m$ be nonempty and compact and let $\bar\varepsilon \in \R$.
    Then $\A$ is an $\bar\varepsilon$-approximation of $\nd$ if and only if $I_\varepsilon(\A,\nd) \leq \bar\varepsilon$.
\end{lemma}
\begin{proof}
    If $\nd \subseteq (\A - \bar\varepsilon d) + K$, then for every $r \in \nd$ there exists $a \in \A$ with $a \leq_K r + \bar\varepsilon d$, so $\bar\varepsilon$ is feasible for the infimum in \Cref{def:epsilon indicator} and $I_\varepsilon(\A,\nd) \leq \bar\varepsilon$.

    Conversely, let $I_\varepsilon(\A,\nd) \leq \bar\varepsilon$ and let $r \in \nd$.
    First of all, $I_\varepsilon(\A,\nd) \leq \bar\varepsilon$ is bounded from above.
    It is also bounded from below, since otherwise a sequence of feasible tolerances $\varepsilon_k \leq -k, k \in \N$ would exist and yield $a^k \in \A$ with $a^k \leq_K r - kd$ for all $k \in \N$.
    In that case, $\tfrac{1}{k}(r - a^k) - d \in K$ would converge to $-d \in K$ by boundedness of $\A$ and closedness of $K$, contradicting $d \in \inner(K)$ and pointedness of $K$.
    Thus, $I_\varepsilon(\A,\nd)$ is finite.

    Now choose a sequence of feasible $\varepsilon_k \downarrow I_\varepsilon(\A,\nd)$ and $a^k \in \A$ with $a^k \leq_K r + \varepsilon_k d$ for all $k \in \N$.
    By compactness, a subsequence of $(a^k)$ converges to some $a \in \A$, and passing to the limit gives $a \leq_K r + I_\varepsilon(\A,\nd)d \leq_K r + \bar\varepsilon d$, using that $K$ is closed.
    Since $r \in \nd$ was arbitrary, $\nd \subseteq (\A - \bar\varepsilon d) + K$.
\end{proof}

Given all of the above, it is possible to derive a clear chain of inequalities that relates the width of a coverage and the $\varepsilon$-indicator of a representation, each read along two different directions, to one another.
\begin{corollary}
    \label{cor:direction constants}
    Let $a,b \in \inner(K)$ be two directions.
    \begin{enumerate}
        \item For every approximation certificate $\mathcal{C} = (\mathcal{I},\mathcal{O})$ with $\mathcal{I} \subseteq \mathcal{O}$ and coverage region $X$, it holds that
              \begin{equation*}
                  \frac{1}{\kappa_K(b \mid a)} \, w_b(X) \; \leq \; w_a(X) \; \leq \; \kappa_K(a \mid b) \, w_b(X).
              \end{equation*}
        \item For all nonempty $\A, R \subseteq \R^m$, with $\hat I^a$ and $\hat I^b$ as in \eqref{eq:indicator gap},
              \begin{equation*}
                  \frac{1}{\kappa_K(b \mid a)} \, \hat I^b(\A,R) \; \leq \; \hat I^a(\A,R) \; \leq \; \kappa_K(a \mid b) \, \hat I^b(\A,R).
              \end{equation*}
    \end{enumerate}
    Moreover, if $K = \set{y \in \R^m}{My \geq 0}$ is polyhedral with $M \in \R^{p \times m}$, then the constant is available in the closed form
    \begin{equation}
        \label{eq:cone constant polyhedral}
        \kappa_K(a \mid b) = \max_{i \in [p]} \; \frac{(Mb)_i}{(Ma)_i},
    \end{equation}
    which for $K = \R^m_+$ reads $\kappa_K(a \mid b) = \max_{i \in [m]} b_i/a_i$.
\end{corollary}
\begin{proof}
    Part (i) is \Cref{lem:cone constant} applied once with the pair $(a,b)$ and once with the pair $(b,a)$, in both cases with the upper set $\mathcal{I}$ and the nonempty set $\mathcal{O}$, combined with \Cref{thm:width equals gap}, which applies since $X \neq \emptyset$ by \Cref{lem:certificate region}~(iii).
    Part (ii) is the same argument with $\A + K$ and $R$, combined with \eqref{eq:indicator gap}.

    For \eqref{eq:cone constant polyhedral} note that $sa - b \in K$ for some $s \geq 0$ is equivalent to $s(Ma)_i \geq (Mb)_i$ for all $i \in [p]$, where $Ma, Mb \in \inner(\R^p_+)$ since $a,b \in \inner(K)$, so that the smallest feasible $s \geq 0$ is the stated maximum.
    For $K = \R^m_+$ we may take $M$ as the identity matrix.
\end{proof}
For the natural ordering cone $K = \R^m_+$, the diagonal direction $a = e$ and an arbitrary direction $b = d \in \inner(\R^m_+)$, part (i) therefore reads
\begin{equation*}
    \Big( \min_{i \in [m]} d_i \Big) \, w_d(X) \; \leq \; w_e(X) \; \leq \; \Big( \max_{i \in [m]} d_i \Big) \, w_d(X),
\end{equation*}
and analogously for part (ii), where for an enclosure $X$ the width $w_e(X)$ coincides with the classical width definition, see \citep{Eichfelder2021}.

Another observation is that due to their compatibility within our framework, one can easily convert and compare the quality measures of different types of approximations, e.g., the width of a coverage and the $\varepsilon$-indicator of a representation.
\begin{lemma}
    \label{lem:representation to enclosure}
    Let $B$ satisfy \Cref{ass:initialization of B} and let $\A \subseteq \mathcal{P} \cap \inner(B)$ be a finite and stable $\varepsilon$-approximation of the nondominated set of \eqref{op:MOP} with a local upper bound set $U(\A)$.
    Then $\enc(\A - \varepsilon d, U(\A))$ is an enclosure of $\nd$ with $w(\enc(\A - \varepsilon d, U(\A))) \leq \varepsilon$.
\end{lemma}
\begin{proof}
    Since $\A$ is an $\varepsilon$-approximation of $\nd$, it holds that $\nd \subseteq (\A - \varepsilon d) + K$, and $\nd \subseteq U(\A) - K$ by \Cref{lem:local upper bounds valid}.
    Thus, $\A - \varepsilon d$ is a lower bound set, $U(\A)$ is an upper bound set, and $\enc(\A - \varepsilon d, U(\A))$ is an enclosure of $\nd$ in the sense of \Cref{def:enclosure}.

    Now consider the two approximation certificates
    \begin{equation*}
        \mathcal{C}_1 := \big(\R^m \setminus \inner(U(\A) - K), \; (\A - \varepsilon d) + K\big), \qquad \mathcal{C}_2 := \big(\A + K, \; (\A - \varepsilon d) + K\big),
    \end{equation*}
    where $\mathcal{C}_1$ is a certificate with $X(\mathcal{C}_1) = \enc(\A - \varepsilon d, U(\A))$ by \Cref{lem:presentation}~(ii) to (iv), and $\mathcal{C}_2$ is the attainable certificate of \Cref{thm:paradigms}~(ii).
    By \Cref{lem:local upper bounds exclude} it holds that $\mathcal{I}_2 = \A + K \subseteq \mathcal{I}_1$, so that $\mathcal{C}_1 \preceq \mathcal{C}_2$ and hence $X(\mathcal{C}_1) \subseteq X(\mathcal{C}_2)$ by \Cref{cor:order and region}~(i).

    Since $\big((\A - \varepsilon d) + K\big) + \varepsilon d = \A + K$, the tolerance $\varepsilon$ is feasible in \Cref{def:directed gap}.
    Moreover, \Cref{thm:width equals gap} applies since $X(\mathcal{C}_2) \neq \emptyset$ by \Cref{lem:certificate region}~(iii) and yields
    \begin{equation*}
        w(X(\mathcal{C}_2)) = \delta_d\big(\A + K \mid (\A - \varepsilon d) + K\big) \leq \varepsilon.
    \end{equation*}
    Since $X(\mathcal{C}_1) \subseteq X(\mathcal{C}_2)$, this gives $w(\enc(\A - \varepsilon d, U(\A))) = w(X(\mathcal{C}_1)) \leq w(X(\mathcal{C}_2)) \leq \varepsilon$.
\end{proof}
We point out that the lower bound set of any enclosure is itself a $0$-approximation of $\nd$, since $\nd \subseteq L + K$ holds by \Cref{def:enclosure}.
More generally, one can derive an $\varepsilon$-approximation from an enclosure of width $\varepsilon$, adding just a minor assumption with respect to the initial area of interest $B$, namely that $B$ does not cut off the shift by $\varepsilon$ where the width is realized.
We formalize this as follows.
\begin{definition}
    \label{def:margin condition}
    Let $B = \enc(L^\prime,U^\prime)$ satisfy \Cref{ass:initialization of B}, let $L \subseteq \R^m$ be nonempty and let $\varepsilon \geq 0$.
    We say that $B$ satisfies the margin condition given $L$ and $\varepsilon$ if for all $l \in L$ and all $u^\prime \in U^\prime$ with $l <_K u^\prime$ it holds that
    \begin{equation*}
        l + \varepsilon d <_K u^\prime.
    \end{equation*}
    For $K = \R^m_+$ and $d = e$ this reads $u^\prime_i - l_i > \varepsilon$ for all $i \in [m]$.
\end{definition}
The margin condition can usually be ensured by a sufficiently generous initial area of interest $B$.
It is needed since the local upper bounds of $\A$ describe $\A + K$ only inside $\inner(B)$, see \Cref{cor:local upper bounds present}, and enforces that wherever an initial upper bound lies strictly above a lower bound of the current enclosure, it still does so after that lower bound has been shifted by the width of the enclosure in the direction $d$.
\begin{theorem}
    \label{thm:width bounds epsilon indicator}
    Let $B = \enc(L^\prime,U^\prime)$ satisfy \Cref{ass:initialization of B}, let $\A \subseteq \mathcal{P} \cap \inner(B)$ be finite, nonempty and stable with local upper bound set $U(\A)$, and let $L \subseteq L^\prime + K$ be nonempty with $\nd \subseteq L + K$.
    Set $\varepsilon := w(\enc(L,U(\A)))$ and assume that $B$ satisfies the margin condition given $L$ and $\varepsilon$.
    Then $\A$ is an $\varepsilon$-approximation of $\nd$, that is $\nd \subseteq (\A - \varepsilon d) + K$, and consequently
    \begin{equation*}
        I_\varepsilon(\A,\nd) \leq w(\enc(L,U(\A))).
    \end{equation*}
\end{theorem}
\begin{proof}
    By \Cref{lem:local upper bounds valid} the set $U(\A)$ is an upper bound set for $\nd$, so $\enc(L,U(\A))$ is an enclosure of $\nd$.

    Now consider the two sets $\mathcal{I} := \R^m \setminus \inner(U(\A) - K)$ and $\mathcal{O} := L + K$, the latter being an upper set.
    Since $U(\A)$ is nonempty and compact, \Cref{lem:presentation}~(iii) shows that $\mathcal{I}$ is a closed upper set with $\R^m \setminus \inner(\mathcal{I}) = U(\A) - K$, and hence
    \begin{equation*}
        X := \mathcal{O} \setminus \inner(\mathcal{I}) = (L + K) \cap \big(U(\A) - K\big) = \enc(L,U(\A)),
    \end{equation*}
    where $X$ is nonempty because $\nd \subseteq L + K$ and $\nd \subseteq U(\A) - K$, and where $\mathcal{I}$ is nonempty because $\A + K \subseteq \mathcal{I}$ by \Cref{lem:local upper bounds exclude}.
    Thus, \Cref{thm:width equals gap} applies and gives $\delta_d(\mathcal{I} \mid \mathcal{O}) = w(X) = \varepsilon$.
    By \Cref{lem:ray structure}~(i) and (iii) the infimum in \Cref{def:directed gap} is attained, so that
    \begin{equation}
        \label{eq:shifted admitted region}
        (L + K) + \varepsilon d \; \subseteq \; \R^m \setminus \inner\big(U(\A) - K\big),
    \end{equation}
    that is, no point of $(L + K) + \varepsilon d$ lies strictly below a local upper bound of $U(\A)$.

    Next, consider $q \in \inner(B)$ with $q \in (L + K) + \varepsilon d$.
    Then \Cref{def:Generalized Local Upper Bound}~(i) together with \Cref{lem:interior of lower set} gives $s(\A) = \inner(B) \cap \inner(U(\A) - K)$, so that $q \notin s(\A)$ by \eqref{eq:shifted admitted region} and hence $q \in \inner(B) \setminus s(\A) \subseteq \A + K$.

    Finally, let $\bar y \in \nd$ be an arbitrary nondominated point and define $p := \bar y + \varepsilon d$.
    Since $\nd \subseteq L + K$ there exists $l \in L$ with $l \leq_K \bar y$, and in particular $p \in (L + K) + \varepsilon d$.
    If $p \in \inner(B)$, then $p \in \A + K$ by the previous paragraph.
    If $p \notin \inner(B)$, then $\varepsilon > 0$, because $\bar y \in \inner(B)$ by \Cref{ass:initialization of B}, and we consider the point $q := l + \varepsilon d \in (L + K) + \varepsilon d$ instead.
    On the one hand, since $l \in L \subseteq L^\prime + K$ there exists $l^\prime \in L^\prime$ with $l^\prime \leq_K l <_K l + \varepsilon d = q$, so that $q \in \inner(L^\prime + K)$.
    On the other hand, since $\bar y \in \inner(B)$ there exists $u^\prime \in U^\prime$ with $\bar y <_K u^\prime$.
    Hence $l \leq_K \bar y <_K u^\prime$, and the margin condition applied to the pair $(l,u^\prime)$ gives $q = l + \varepsilon d <_K u^\prime$, so that $q \in \inner(U^\prime - K)$.
    Thus $q \in \inner(B)$ and in particular $q \in \A + K$ by the previous paragraph.
    In addition, $p - q = \bar y - l \in K$ together with $\A + K$ being an upper set yields $p \in \A + K$ as well.

    Hence, for every $\bar y \in \nd$ there exists $z \in \A$ with $z \leq_K \bar y + \varepsilon d$.
    This is $\nd \subseteq (\A - \varepsilon d) + K$, so $\A$ is an $\varepsilon$-approximation of $\nd$ and $I_\varepsilon(\A,\nd) \leq \varepsilon$ follows from \Cref{def:epsilon indicator}.
\end{proof}
Every lower bound set that an enclosure algorithm maintains is admissible in \Cref{thm:width bounds epsilon indicator}, as long as it refines the initial set $L^\prime$.
One concrete choice is a local lower bound set $L(N)$ given a finite, nonempty and stable set $N \subseteq \inner(B) \setminus (f(S) + \inner(K))$, which is a lower bound set for $\nd$ by \Cref{lem:local upper bounds valid} and satisfies $L(N) \subseteq B \subseteq L^\prime + K$.
Taking $N := \A$ is possible whenever $\A$ consists of weakly nondominated points.

Combining the two results above characterizes in which sense the width of a coverage and the $\varepsilon$-indicator of a representation determine each other.
\begin{theorem}
    \label{thm:width bounds epsilon indicator chain}
    Let $B = \enc(L^\prime,U^\prime)$ satisfy \Cref{ass:initialization of B}, let $\A \subseteq \mathcal{P} \cap \inner(B)$ be finite, nonempty and stable with local upper bound set $U(\A)$, and let $L \subseteq L^\prime + K$ be nonempty with $\nd \subseteq L + K$.
    Further, let $B$ satisfy the margin condition given $L$ and $w(\enc(L,U(\A)))$, and set $\varepsilon^\ast := I_\varepsilon(\A,\nd)$.
    Then it holds that
    \begin{equation}
        \label{eq:width epsilon chain}
        w\big(\enc(\A - \varepsilon^\ast d,\, U(\A))\big) \;\leq\; \varepsilon^\ast \;=\; I_\varepsilon(\A,\nd) \;\leq\; w\big(\enc(L,U(\A))\big).
    \end{equation}
\end{theorem}
\begin{proof}
    The right inequality is \Cref{thm:width bounds epsilon indicator}, which in particular shows $\varepsilon^\ast < \infty$, and $\varepsilon^\ast \geq 0$ holds by the discussion following \eqref{eq:indicator gap}, since $\A \subseteq \mathcal{P}$.
    Since $\A$ is finite and hence compact, \Cref{lem:approximation indicator equivalence} applied with $\bar\varepsilon := \varepsilon^\ast$ shows that $\A$ is an $\varepsilon^\ast$-approximation of $\nd$.
    Hence \Cref{lem:representation to enclosure} applies with $\varepsilon := \varepsilon^\ast$ and yields the left inequality.
\end{proof}

The outer two terms of \eqref{eq:width epsilon chain} are widths of enclosures built with the same upper bound set $U(\A)$, and they differ only in the lower bound set.
The right one holds for every admissible $L$, so it is only as good as the lower bound set that is available.
In fact, even for an exact representation $\A = \nd$ and the local lower bound set $L := L(\A)$ the right hand side can be arbitrarily bad.
\begin{example}
    \label{ex:associated width bad}
    Let $m = 2$ with the natural ordering cone $K = \R^2_+$ and $d = e$, fix $c \geq 1$, and consider a problem \eqref{op:MOP} with $\nd = \{(0,c),(c,0)\}$ and the area of interest $B = \enc(\{(-1,-1)\},\{(3c,3c)\}) = [(-1,-1),(3c,3c)]$, which satisfies \Cref{ass:initialization of B}.
    Let $\A = \nd$ be the exact representation, so that $I_\varepsilon(\A,\nd) = 0$, and let $L := L(\A)$.
    A direct computation of the search regions yields
    \begin{equation*}
        L(\A) = \{(0,0),\, (-1,c),\, (c,-1)\}, \qquad U(\A) = \{(c,c),\, (3c,0),\, (0,3c)\}.
    \end{equation*}
    The pair $((0,0),(c,c))$ yields $\sigma((0,0),(c,c)) = c$, while every other admissible pair yields $\sigma \in \{0,1\}$, so that $w(\enc(L(\A),U(\A))) = c$.
    The margin condition given $L(\A)$ and $\varepsilon = c$ holds, since the three shifted lower bounds $(c,c)$, $(c-1,2c)$ and $(2c,c-1)$ are all componentwise smaller than $(3c,3c)$.
    Hence \Cref{thm:width bounds epsilon indicator} applies, and its right hand side is $c$, which can be made arbitrarily large by an according choice of $c$, while the representation itself is exact.
\end{example}
The width-attaining box $[(0,0),(c,c)]$ spans exactly the gap between the two nondominated points, so the width of that particular enclosure measures the disconnectedness of $\nd$, which is a property of the problem.
This is one of the reasons why most enclosure algorithms use different sets of update points for the lower and the upper bound set, see for instance \citep{Eichfelder2023}.

We close this section with a comparison of the staircase and the convex reading of the same representation.
Inner approximations $\mathcal{I} \subseteq \mathcal{P}$ that are generated by a finite set $\A \subseteq \mathcal{P}$, e.g., by a representation or by local bound sets, usually have a staircase structure for $K = \R^m_+$.
At least for convex problems \eqref{op:MOP}, it is to be expected that a convex inner approximation is more informative and of higher quality than a staircase one.
\begin{lemma}
    \label{lem:convexification bound}
    Assume that the upper image $\mathcal{P}$ is convex and let $\A, L \subseteq \R^m$ be nonempty and compact with $\A \subseteq \mathcal{P}$ and $\nd \subseteq L + K$, presenting the certificate $\mathcal{C} = (\A + K, L + K)$ as in \Cref{lem:presentation}.
    Then $P_{\mathrm{in}} := \conv(\A) + K$ is closed with $P_{\mathrm{in}} \subseteq \mathcal{P}$ and
    \begin{equation*}
        \delta_d(P_{\mathrm{in}} \mid L+K) \leq \delta_d(\A + K \mid L + K).
    \end{equation*}
\end{lemma}
\begin{proof}
    We observe that $P_{\mathrm{in}}$ is closed, since the convex hull of a compact subset of $\R^m$ is compact and the sum of a compact and a closed set is closed.
    From $\A \subseteq \mathcal{P}$ and convexity of $\mathcal{P}$ we get $\conv(\A) \subseteq \mathcal{P}$, hence $P_{\mathrm{in}} \subseteq \mathcal{P} + K = \mathcal{P}$.

    Since $\A \subseteq \conv(\A)$, we have $\A + K \subseteq P_{\mathrm{in}}$, and thus for every $\varepsilon \geq 0$ with $(L + K) + \varepsilon d \subseteq (\A + K)$ it holds that $(L + K)  + \varepsilon d \subseteq P_{\mathrm{in}} $ as well.
    By \Cref{def:directed gap}, this yields $\delta_d(P_{\mathrm{in}} \mid L + K) \leq \delta_d(\A + K \mid L + K)$.
\end{proof}
By \Cref{lem:attainable certificate}, the pair $(P_{\mathrm{in}},L+K)$ is an approximation certificate.
In case the set $\A$ is an $\varepsilon$-approximation of $\nd$, this quality transfers directly to the directed gap of the inner and outer approximations.
\begin{corollary}
    \label{cor:guarantee convexifies}
    In the situation of \Cref{lem:convexification bound}, let $\A$ be in addition stable and an $\varepsilon$-approximation of $\nd$ for some $\varepsilon > 0$, and let $L := \A - \varepsilon d$, which is the certificate of \Cref{thm:paradigms}~(ii).
    Then $\delta_d(P_{\mathrm{in}} \mid L+K) \leq \delta_d(\A + K \mid L + K) = \varepsilon$.
\end{corollary}
\begin{proof}
    Since $(\A - \varepsilon d) + \varepsilon d = \A$, the tolerance $\varepsilon$ is feasible for the directed gap.
    For $0 \leq t < \varepsilon$ and $a \in \A$, feasibility of $t$ would give $a - (\varepsilon - t)d \in \A + K$ and hence supply $a^\prime \in \A$ with $a^\prime \leq_K a - (\varepsilon - t)d <_K a$, contradicting stability of $\A$.
    The inequality follows from \Cref{lem:convexification bound}.
\end{proof}

\section{Volume-type quality measures}
\label{section:volume measures}
While a majority of quality measures for approximations in multi-objective optimization is based on gaps and distances, there are also volume-type quality measures.
One property of volume-type measures is that they are more sensitive to the absolute improvement of an approximation with each additional point/iteration, while gap-type measures can be interpreted to be sensitive to the worst-case improvement.
This might be one of the reasons why the hypervolume indicator, see \citep{Zitzler1998,Zitzler1999}, is among the most-used quality measures for approximations of the nondominated set, especially for representations.
In its original formulation, the hypervolume indicator denotes the volume of the part of the criterion space that a set of attainable points dominates, measured against a reference point.
We introduce here a generalized version, which measures dominance with respect to the ordering cone $K$, admits an entire reference set, and allows to represent volume-type quality measures for a broad class of approximation certificates (beyond representations) in a unified way.
\begin{definition}
    \label{def:Hypervolume Indicator}
    Let $\uref \subseteq \R^m$ be a nonempty and compact reference set and let $\A \subseteq \R^m$ be nonempty.
    Then
    \begin{equation*}
        H(\A,\uref) := \Lambda\left((\A+K) \cap (\uref-K)\right)
    \end{equation*}
    is called the (generalized) hypervolume indicator given $\A$ and $\uref$.
\end{definition}
In the default case $K = \R^m_+$ with a single reference point $r \in \R^m$ and $\uref := \{r\}$ this is exactly the hypervolume indicator of \citep{Zitzler1998,Zitzler1999}.
We remark that for an upper set $\A \subseteq \R^m$ we have $H(\A,\uref) = \Lambda(\A \cap (\uref - K))$, and that $H(\A,\uref)$ is finite whenever $\A$ is in addition compact, by \eqref{eq:compact intersection}, while it may be infinite in general.
What is more, comparing \Cref{def:Hypervolume Indicator} with \Cref{def:enclosure} shows that the hypervolume indicator is closely related to the volume of an enclosure, since for nonempty and compact bound sets $L,U \subseteq \R^m$ as in \Cref{def:enclosure} it holds that
\begin{equation}
    \label{eq:hypervolume enclosure identity}
    H(L,U) = \Lambda\left((L + K) \cap (U - K)\right) = \vol(\enc(L,U)).
\end{equation}

We remark that the hypervolume indicator of the excluded region is to be maximized and the one of the admitted region is to be minimized, so that $\mathcal{C} \mapsto -H(\mathcal{I},\uref)$ and $\mathcal{C} \mapsto H(\mathcal{O},\uref)$ are refinement-monotone quality measures in the sense of \Cref{def:certificate functional}, see the upcoming \Cref{thm:monotonicity volume}~(ii).
What is more, the hypervolume indicators of the two components of a single approximation certificate differ exactly by the volume that its coverage region blocks within the reference set.
\begin{lemma}
    \label{lem:volume identity}
    Let $\mathcal{C} = (\mathcal{I},\mathcal{O})$ be an approximation certificate with coverage region $X$ and let $\uref \subseteq \R^m$ be nonempty and compact.
    If $\mathcal{I} \subseteq \mathcal{O}$ and $H(\mathcal{I},\uref) < \infty$, then it holds that
    \begin{equation}
        \label{eq:master volume identity}
        H(\mathcal{O},\uref) - H(\mathcal{I},\uref) = \Lambda\big(X \cap (\uref - K)\big).
    \end{equation}
\end{lemma}
\begin{proof}
    Define $W := \uref - K$.
    Since $\mathcal{I} \subseteq \mathcal{O}$ and $H(\mathcal{I},\uref) < \infty$, we get
    \begin{equation*}
        H(\mathcal{O},\uref) - H(\mathcal{I},\uref) = \Lambda\big((\mathcal{O} \setminus \mathcal{I}) \cap W\big) = \Lambda\big((\mathcal{O} \setminus \inner(\mathcal{I})) \cap W\big) = \Lambda(X \cap W),
    \end{equation*}
    where the second equality uses $\Lambda(\partial \mathcal{I}) = 0$, see \Cref{lem:null boundary}.
\end{proof}
Along the refinement order for approximation certificates, both hypervolume indicators and the volume of the coverage region are monotone.
\begin{theorem}
    \label{thm:monotonicity volume}
    Let $\mathcal{C}_1 \preceq \mathcal{C}_2$ be approximation certificates with coverage regions $X_1$ and $X_2$, and let $\uref \subseteq \R^m$ be nonempty and compact.
    Then it holds that
    \begin{enumerate}
        \item $\vol(X_1) \leq \vol(X_2)$,
        \item $H(\mathcal{I}_1,\uref) \geq H(\mathcal{I}_2,\uref)$ and $H(\mathcal{O}_1,\uref) \leq H(\mathcal{O}_2,\uref)$,
        \item If in addition $\mathcal{I}_j \subseteq \mathcal{O}_j$ and $H(\mathcal{I}_j,\uref) < \infty$ for $j = 1,2$, then
              \begin{equation*}
                  H(\mathcal{O}_1,\uref) - H(\mathcal{I}_1,\uref) \leq H(\mathcal{O}_2,\uref) - H(\mathcal{I}_2,\uref).
              \end{equation*}
    \end{enumerate}
\end{theorem}
\begin{proof}
    Monotonicity of $\Lambda$ and $X_1 \subseteq X_2$ immediately imply (i).
    Similarly, (ii) follows from the monotonicity of $\Lambda$ on $\mathcal{I}_2 \cap (\uref - K) \subseteq \mathcal{I}_1 \cap (\uref - K)$ and on $\mathcal{O}_1 \cap (\uref - K) \subseteq \mathcal{O}_2 \cap (\uref - K)$.
    For (iii), \Cref{lem:volume identity} gives $H(\mathcal{O}_j,\uref) - H(\mathcal{I}_j,\uref) = \Lambda(X_j \cap (\uref - K))$ for $j = 1,2$, and the claim follows from (i) applied to $X_j \cap (\uref - K)$.
\end{proof}

Thus, the hypervolume indicator of an approximation certificate is refinement-monotone, and so is the difference of the hypervolume indicators of the outer and the inner approximation.
For an attainable certificate the two values enclose the hypervolume with respect to the true nondominated set, and refining the certificate shrinks that enclosing interval.
\begin{lemma}
    \label{lem:certified hypervolume interval}
    Let $\uref \subseteq \R^m$ be nonempty and compact.
    \begin{enumerate}
        \item Every attainable approximation certificate $\mathcal{C} = (\mathcal{I},\mathcal{O})$ satisfies
              \begin{equation*}
                  H(\mathcal{I},\uref) \leq H(\mathcal{P},\uref) \leq H(\mathcal{O},\uref),
              \end{equation*}
              and for attainable certificates $\mathcal{C}_1 \preceq \mathcal{C}_2$ it holds that
              \begin{equation*}
                  \big[H(\mathcal{I}_1,\uref),\ H(\mathcal{O}_1,\uref)\big] \; \subseteq \; \big[H(\mathcal{I}_2,\uref),\ H(\mathcal{O}_2,\uref)\big].
              \end{equation*}
        \item Let $\A \subseteq \mathcal{P}$ be nonempty and compact and let $L \subseteq \R^m$ be nonempty and compact with $\nd \subseteq L + K$.
              Then
              \begin{equation*}
                  H(\A,\uref) \;\leq\; H(\nd,\uref) \;\leq\; H(L,\uref),
              \end{equation*}
              all three quantities are finite, and $H(\nd,\uref)$ therefore lies in an interval whose endpoints are computable from $\A$ and $L$ alone with
              \begin{equation}
                  \label{eq:certified gap}
                  H(\nd,\uref) - H(\A,\uref) \leq \operatorname{gap}(\A,L,\uref) := H(L,\uref) - H(\A,\uref).
              \end{equation}
    \end{enumerate}
\end{lemma}
\begin{proof}
    For (i), attainability gives $\mathcal{I} \subseteq \mathcal{P} \subseteq \mathcal{O}$, so monotonicity of $\Lambda$ yields the two inequalities, and the inclusion of the intervals is \Cref{thm:monotonicity volume}~(ii).
    For (ii), \Cref{lem:closed generator} applied to $\A$ and \Cref{lem:presentation}~(ii) applied to $L$ make $(\A + K, L + K)$ an attainable certificate by \Cref{lem:attainable certificate}, so (i) applies to it.
    Further, $H(\A,\uref) = H(\A + K,\uref)$ and $H(L,\uref) = H(L + K,\uref)$ hold by \Cref{def:Hypervolume Indicator} and $H(\nd,\uref) = H(\mathcal{P},\uref)$ by \Cref{lem:external stability}, which yields the two inequalities.
    Finiteness of the three quantities follows from \eqref{eq:compact intersection} with $M^\prime := \uref$, applied with $M := \A$, with $M := f(S)$ together with $\nd + K = f(S) + K$, and with $M := L$.
\end{proof}

We remark that the hypervolume indicator does not by itself quantify the gap between an approximation $\A$ and the nondominated set $\nd$, although one can of course consider the difference of the hypervolume indicators of both sets as in \eqref{eq:certified gap}.
A volume-type measure that directly quantifies that gap is the difference volume, see for instance \citep{Diessel2022}.
Up to the order of its arguments and the restriction to an area of interest, it is the binary hypervolume indicator of Zitzler et al.\ \citep{Zitzler2008}, and it is closely related to the hyperarea difference of Wu and Azarm \citep{Wu2001}.
Again, we generalize the definition to the ordering cone $K$.
\begin{definition}
    \label{def:difference volume}
    Let $\A, Y \subseteq \R^m$ be two nonempty sets and let $B \subseteq \R^m$ be an initial area of interest satisfying \Cref{ass:initialization of B}.
    Then
    \begin{equation*}
        \delta_{vol}(\A,Y) := \Lambda\left(\left((Y + K) \setminus (\A + K)\right) \cap B\right)
    \end{equation*}
    is called the difference volume of $\A$ and $Y$ with respect to $B$.
\end{definition}
For $Y = \nd$ the difference volume measures the part of the area of interest that is dominated by $\nd$ and not yet by $\A$, which is what the hypervolume indicator does not report.
As already indicated in \citep{Diessel2022}, the difference volume is indeed a difference of hypervolume indicators.
\begin{lemma}
    \label{lem:difference volume identity}
    Let $B = \enc(L^\prime,U^\prime)$ satisfy \Cref{ass:initialization of B}, set $\uref := U^\prime$, and let $M,M^\prime \subseteq L^\prime + K$ be nonempty.
    Then $H(M,\uref) = \Lambda\big((M + K) \cap B\big) \leq \Lambda(B) < \infty$ and
    \begin{equation}
        \label{eq:difference volume of hypervolumes}
        H(M^\prime,\uref) - H(M,\uref) = \delta_{vol}(M,M^\prime) - \delta_{vol}(M^\prime,M).
    \end{equation}
    If in addition $M + K \subseteq M^\prime + K$, then
    \begin{equation}
        \label{eq:difference volume of hypervolumes nested}
        H(M^\prime,\uref) - H(M,\uref) = \delta_{vol}(M,M^\prime).
    \end{equation}
\end{lemma}
\begin{proof}
    From $M \subseteq L^\prime + K$ we get $M + K \subseteq L^\prime + K$ and hence
    \begin{equation*}
        (M + K) \cap (U^\prime - K) = (M + K) \cap (L^\prime + K) \cap (U^\prime - K) = (M + K) \cap B,
    \end{equation*}
    which is of finite measure since $B$ is compact by \eqref{eq:compact intersection}, and the same applies to $M^\prime$.
    Writing $P := (M + K) \cap B$ and $Q := (M^\prime + K) \cap B$, additivity of the Lebesgue measure gives $\Lambda(Q) - \Lambda(P) = \Lambda(Q \setminus P) - \Lambda(P \setminus Q)$, which is \eqref{eq:difference volume of hypervolumes} by \Cref{def:difference volume}.
    If $M + K \subseteq M^\prime + K$, then $P \setminus Q = \emptyset$ and therefore $\delta_{vol}(M^\prime,M) = 0$.
\end{proof}
The nondominated set itself satisfies the assumptions of \Cref{lem:difference volume identity}, which yields the following results one would intuitively assume to hold for the difference volume and hypervolume indicators with regards to approximations $\A$ and the nondominated set $\nd$.
\begin{corollary}
    \label{cor:difference volume readings}
    Let $B = \enc(L^\prime,U^\prime)$ satisfy \Cref{ass:initialization of B} and set $\uref := U^\prime$.
    \begin{enumerate}
        \item For every nonempty $\A \subseteq \mathcal{P}$ it holds that $\delta_{vol}(\A,\nd) = H(\nd,\uref) - H(\A,\uref)$.
        \item For all nonempty $\A^1,\A^2 \subseteq \mathcal{P}$ it holds that $\delta_{vol}(\A^1,\nd) - \delta_{vol}(\A^2,\nd) = H(\A^2,\uref) - H(\A^1,\uref)$.
    \end{enumerate}
\end{corollary}
\begin{proof}
    Every nonempty $\A \subseteq \mathcal{P}$ satisfies $\A \subseteq L^\prime + K$, since $\mathcal{P} = \nd + K$ by \Cref{lem:external stability} and $\nd \subseteq B \subseteq L^\prime + K$ by \Cref{ass:initialization of B}.
    Further, it satisfies $\A + K \subseteq \nd + K$.
    Hence, \eqref{eq:difference volume of hypervolumes nested} applies with $M := \A$ and $M^\prime := \nd$, which is (i), and subtracting two instances of (i) gives (ii).
\end{proof}
Statement (ii) shows that comparing two approximations through their difference volumes with respect to $\nd$ does not require knowledge of $\nd$ at all.
Moreover, we observe that the length of the certified interval of \Cref{lem:certified hypervolume interval}~(ii) is exactly the difference volume of $\A$ and $L$.
\begin{corollary}
    \label{cor:certified hypervolume initial reference}
    Let $B = \enc(L^\prime,U^\prime)$ satisfy \Cref{ass:initialization of B} and set $\uref := U^\prime$.
    Further, let $\A \subseteq \mathcal{P}$ be nonempty and compact, and let $L \subseteq L^\prime + K$ be nonempty and compact with $\nd \subseteq L + K$.
    Then $H(\A,U^\prime) \leq H(\nd,U^\prime) \leq H(L,U^\prime)$ and
    \begin{equation}
        \label{eq:certified interval initial reference}
        H(L,U^\prime) - H(\A,U^\prime) = \Lambda\left( \left( (L + K) \setminus (\A + K) \right) \cap B \right) = \delta_{vol}(\A,L).
    \end{equation}
\end{corollary}
\begin{proof}
    The inequalities are \Cref{lem:certified hypervolume interval}~(ii).
    As in the proof of \Cref{cor:difference volume readings} we have $\A \subseteq L^\prime + K$ and $\A + K \subseteq \nd + K \subseteq L + K$, so \eqref{eq:difference volume of hypervolumes nested} applies with $M := \A$ and $M^\prime := L$.
\end{proof}

The deficit bound \eqref{eq:certified gap} is therefore as tight as the lower bound set reproduces the upper set of $\nd$ on $\inner(B)$, and it is attained whenever $L + K = \nd + K$.
We point out that a finite lower bound set can attain the bound only if $(\nd + K) \cap \inner(B)$ coincides with a finite union of translated cones $\{l\} + K$, which is in general not the case.

In case $\A \subseteq \mathcal{P} \cap \inner(B)$ is finite, nonempty and stable, the difference volume of \Cref{cor:certified hypervolume initial reference} can be computed as the volume of an enclosure.
\begin{lemma}
    \label{lem:certified interval enclosure}
    Let $B$ satisfy \Cref{ass:initialization of B}, let $\A \subseteq \mathcal{P} \cap \inner(B)$ be finite, nonempty and stable with local upper bound set $U(\A)$, and let $L \subseteq \R^m$ be nonempty and compact with $\nd \subseteq L + K$ and $\enc(L,U(\A)) \subseteq B$.
    Then $\enc(L,U(\A))$ is an enclosure of $\nd$ and
    \begin{equation}
        \label{eq:coupling identity}
        \Lambda\left( \left( (L + K) \setminus (\A + K) \right) \cap B \right) \;=\; \vol\big(\enc(L,U(\A))\big).
    \end{equation}
\end{lemma}
\begin{proof}
    By \Cref{lem:local upper bounds valid} the set $U(\A)$ is an upper bound set for $\nd$, so $\enc(L,U(\A))$ is an enclosure of $\nd$.
    Write $D := ( (L + K) \setminus (\A + K) ) \cap B$ and $E := \enc(L,U(\A))$, both of which are measurable.
    Taking complements within $\inner(B)$ in \Cref{cor:local upper bounds present} gives
    \begin{equation*}
        \inner(B) \setminus (\A + K) = \inner(B) \cap \inner\big(U(\A) - K\big),
    \end{equation*}
    and intersecting this identity with the upper set $L + K$ yields $D \cap \inner(B) = E \cap \inner(B) \cap \inner(U(\A) - K)$.
    Hence $D \setminus E \subseteq \partial B$, and $E \setminus D \subseteq \partial B \cup \partial(U(\A) - K)$ by $E \subseteq B$ and $E \subseteq U(\A) - K$.
    Both exception sets are null sets by \Cref{lem:null boundary}, so $\Lambda(D) = \Lambda(E)$.
\end{proof}
Under the assumptions of \Cref{cor:certified hypervolume initial reference} and \Cref{lem:certified interval enclosure}, the certified gap \eqref{eq:certified gap} with $\uref := U^\prime$ is therefore
\begin{equation*}
    \operatorname{gap}(\A,L,U^\prime) = \delta_{vol}(\A,L) = \vol\big(\enc(L,U(\A))\big).
\end{equation*}
In particular, if in addition to a finite representation $\A \subseteq \mathcal{P} \cap \inner(B)$ of the nondominated set, a lower bound set $L \subseteq \R^m$ of an enclosure $\enc(L,U(\A)) \subseteq B$ is available, then the volume of the enclosure provides an upper bound on the gap of the hypervolume indicator of that representation compared to the true nondominated set.
This addresses the common criticism that the absolute value of the hypervolume indicator says little about the quality of a representation, since the hypervolume indicator of the nondominated set is unknown.

We close this section with the remark that several volume-type quality measures from the literature can be interpreted as instances of the certified gap \eqref{eq:certified gap}, and thus fall within our generalized framework.
For bound sets of bi-objective combinatorial problems, this hypervolume gap appears in Ehrgott and Gandibleux \citep{Ehrgott2007}, who normalize it by the hypervolume indicator of the lower bound set with respect to a single reference point.
Adelgren and Gupte \citep{Adelgren2022} report at each node of their branch-and-bound method the (normalized) hypervolume gap $100 \cdot \operatorname{gap}(U_{s^\ast}, DB_{s^\ast}, OS) / H(DB_{s^\ast}, OS)$, where $DB_{s^\ast}$ denotes the node's relaxation-based lower bound set, $U_{s^\ast}$ the incumbent set of attainable points, and $OS$ a fixed global reference rectangle.
This is an instance of the certified gap \eqref{eq:certified gap} for $\A := U_{s^\ast}$, $L := DB_{s^\ast}$ and $\uref := OS$.
In addition, they use a Hausdorff gap, as discussed after \Cref{thm:width equals gap}.

Also Bau{\ss} and Stiglmayr \citep{Bauss2024} use hypervolume gaps for node selection in bi-objective branch-and-bound.
Their total hypervolume gap approximates, by a decomposition into triangles and trapezoids, the area of the staircase region between a node's lower bound set and the local upper bounds of the incumbent list.
This is the case $m = 2$ and $K = \R^2_+$ of the gap formula \eqref{eq:coupling identity} for $\A$ the incumbent list and $L$ a combination of the lower bound sets of the nodes.

Both of these sources work with the natural ordering cone, whereas none of the results of this section uses any property of $K$ beyond the standing assumptions, so the same measures and the same guarantees are available for an arbitrary ordering cone.

\section{Conversion of gap and volume-type measures}
\label{section:gaps to volumes}
\begin{figure}[tb]
    \centering
    \includegraphics[scale=1.2]{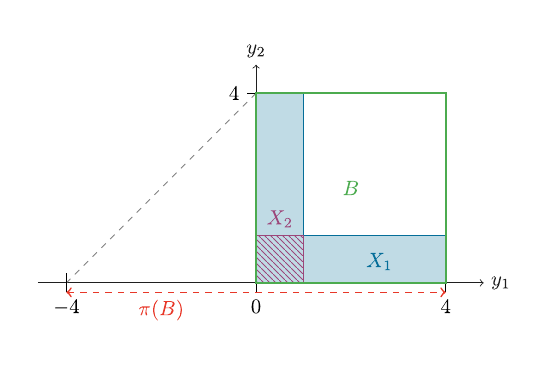}
    \caption{Example of gap-type and volume-type measures for $m = 2$, $K = \R^2_+$ and $d = e$.
        Projecting $B = [(0,0),(4,4)]$ (outlined in green) along $e$ onto the $y_1$-axis gives the shadow $\pi(B) = [-4,4]$ (represented in dashed red line), so that $\Sigma(B) = 8$.
        The sets $X_1 = \set{y \in B}{\min\{y_1,y_2\} \leq 1}$ (shaded in blue) and $X_2 = [(0,0),(1,1)]$ (hatched in purple) both have width $w(X_1) = w(X_2) = 1$.
        Hence, it holds that $1 = \theta\,w(X_1)^2 \leq \vol(X_1) = 7 \leq w(X_1)\,\Sigma(B) = 8$ and $1 = \theta\,w(X_2)^2 \leq \vol(X_2) = 1 \leq w(X_2)\,\Sigma(B) = 8$.}
    \label{fig:gap volume}
\end{figure}

The two preceding sections established a general framework for gap-type and volume-type quality measures of approximation certificates that cover a majority of the most used measures in the literature.
In particular, given that common framework, most gap-type measures from the literature can be compared with one another, and so can volume-type measures.
This section completes the theory on unifying quality measures and shows under which assumptions gap-type measures can be compared to volume-type measures, and vice versa.
The key component for this is an inherent relation between the width and the volume of a set, obtained by decomposing that set into its fibres in the direction $d$.
Two constants govern that relation, and both of them are determined by the ordering cone $K$, by the direction $d$ and by the area of interest alone.
\begin{theorem}
    \label{thm:width volume}
    Let $\theta := \Lambda([0,d])$ be the volume of the order interval spanned by $0$ and $d \in \inner(K)$, and for a nonempty compact set $M \subseteq \R^m$ let
    \begin{equation}
        \label{eq:diagonal shadow}
        \Sigma(M) \;:=\; \Lambda_{m-1}\big(\pi(M)\big)
    \end{equation}
    be the $(m-1)$-dimensional volume of the projection of $M$ along the direction $d$, with $\pi$ as in \eqref{eq:diagonal fibres}, which we call the shadow of $M$.
    Then $\theta > 0$, the value $\Sigma(M)$ is finite and monotone with respect to inclusion, and it holds that
    \begin{enumerate}
        \item $\vol(X) \leq w(X) \cdot \Sigma(M)$ for every nonempty measurable set $X \subseteq M$,
        \item $\vol(X) \geq \theta \cdot w(X)^m$ for every nonempty measurable and order-convex set $X \subseteq \R^m$.
    \end{enumerate}
    In particular, with $B$ satisfying \Cref{ass:initialization of B} and $\Sigma(B)$ as in \eqref{eq:diagonal shadow}, every nonempty measurable and order-convex set $X \subseteq B$ satisfies
    \begin{equation}
        \label{eq:width volume}
        \theta \cdot w(X)^m \;\leq\; \vol(X) \;\leq\; w(X) \cdot \Sigma(B).
    \end{equation}
\end{theorem}
\begin{proof}
    Since $d \in \inner(K)$, we have $\theta > 0$.
    The shadow $\pi(M)$ is compact as the image of a compact set under a continuous function, so $\Sigma(M)$ is finite, and it is monotone by definition of $\pi$.

    To prove (i), we use the fibre decomposition \eqref{eq:diagonal fibres} and abbreviate $F_v := F_v(X)$.
    Let $t_1, t_2 \in F_v$ with $t_1 \leq t_2$ and put $z := \Phi(v,t_1) \in X$.
    Then $z + (t_2-t_1)d = \Phi(v,t_2) \in X$, so $t_2 - t_1$ is admissible in the supremum \eqref{eq:region width} and hence $t_2 - t_1 \leq w(X)$.
    Every fibre therefore has length at most $w(X)$ and thus $\Lambda_1(F_v) \leq w(X)$, while $F_v = \emptyset$ for $v \notin \pi(X)$.
    Since $\Phi$ preserves the Lebesgue measure, integrating over $\pi(X) \subseteq \pi(M)$ yields $\vol(X) \leq w(X) \cdot \Lambda_{m-1}(\pi(M))$.

    To prove (ii), let $(t_n)_\N \subseteq \R_+$ with $t_n \uparrow w(X)$ and define a corresponding sequence $(z^n)_\N \subseteq \R^m$ so that $z^n, z^n + t_nd \in X$ for all $n \in \N$.
    Order-convexity gives $[z^n, z^n + t_nd] \subseteq X$, and we have $[z^n, z^n + t_nd] = \{z^n\} + t_n [0,d]$, so that $\vol(X) \geq t_n^m \theta$ for every $n \in \N$ and $\vol(X) \geq \theta w(X)^m$ in the limit.

    The chain \eqref{eq:width volume} is (i) and (ii) with $M := B$, which is nonempty and compact by \Cref{ass:initialization of B} and \eqref{eq:compact intersection}.
\end{proof}
In the default case $K = \R^m_+$ with $d = e$, \eqref{eq:width volume} reads $w(X)^m \leq \vol(X) \leq w(X)\,\Sigma(B)$, and for a box $[l,u]$ with edge lengths $c_i := u_i - l_i$ the shadow satisfies
\begin{equation}
    \label{eq:diagonal shadow box}
    \Sigma([l,u]) \;=\; \sum_{j \in [m]} \ \prod_{i \in [m] \setminus \{j\}} c_i.
\end{equation}
By monotonicity of $\Sigma$, the constant for an arbitrary area of interest $B$ may always be replaced by \eqref{eq:diagonal shadow box} for the smallest box containing $B$.
An illustration of the relation between width and volume is given in \Cref{fig:gap volume}.

We also point out that no result of this paper requires normalized objective functions.
More precisely, for $K = \R^m_+$ and $T := \diag(s)$ with $s \in \inner(\R^m_+)$, rescaling $f$, $d$, $B$ and $\uref$ to $Tf$, $Td$, $TB$ and $T\uref$ leaves all gap-type measures unchanged and multiplies all volumes, $\theta$ and $\Sigma(B)$ by $\det(T)$.
Normalizing the objective functions while keeping $d = e$ therefore amounts to the choice $d = T^{-1}e$ for the original problem, whose effect on the gap-type measures is quantified in \Cref{cor:direction constants}.
For a box $B = [l^\prime,u^\prime]$ and $d := u^\prime - l^\prime$, the width $w(X)$ is measured in multiples of $u^\prime - l^\prime$, and the chain \eqref{eq:width volume} takes the form $w(X)^m \leq \vol(X)/\vol(B) \leq m\,w(X)$.

The relation between width and volume bounds a coverage region's volume by every gap-type measure of \Cref{section:gap measures}, at a constant that is determined by the ordering cone, the corresponding directions and the area of interest alone.
\begin{corollary}
    \label{cor:gap to volume}
    Let $B$ satisfy \Cref{ass:initialization of B}, let $\mathcal{C} = (\mathcal{I},\mathcal{O})$ be an approximation certificate with $\mathcal{I} \subseteq \mathcal{O}$ and coverage region $X$, and let $b \in \inner(K)$ be an arbitrary direction.
    Then it holds that
    \begin{equation*}
        \vol(X \cap B) \;\leq\; \delta_d(\mathcal{I} \mid \mathcal{O}) \cdot \Sigma(B)
        \;\leq\; \kappa_K(d \mid b) \cdot \delta_b(\mathcal{I} \mid \mathcal{O}) \cdot \Sigma(B).
    \end{equation*}
\end{corollary}
\begin{proof}
    By \Cref{lem:certificate region}~(iv) the set $X \cap B$ is nonempty, measurable, order-convex and contained in $B$.
    So \eqref{eq:width volume} gives $\vol(X \cap B) \leq w(X \cap B)\,\Sigma(B)$, and $w(X \cap B) \leq w(X)$ because the feasible set of \eqref{eq:region width} only shrinks under inclusion.
    By \Cref{thm:width equals gap}, $w(X) = \delta_d(\mathcal{I} \mid \mathcal{O})$.
    The second inequality is \Cref{lem:cone constant} with the two directions $d$ and $b$.
\end{proof}
For the sandwich certificate of \Cref{thm:paradigms}~(iv) this bounds the volume of the coverage region inside the area of interest by the sandwich gap in any of the direction conventions of \Cref{section:gap measures}, with the constant $\kappa_K(d \mid b)\,\Sigma(B)$, which by \eqref{eq:cone constant polyhedral} is available in closed form for a polyhedral ordering cone.

The remainder of this section applies \Cref{cor:gap to volume} for the individual approximation paradigms, where the general constant takes the concrete form of the quantities that the corresponding algorithms report, namely for a representation together with an enclosure in \Cref{cor:width controlled interval}, for an enclosure alone in \Cref{cor:width controlled gap}, and for a representation with an a priori guarantee in \Cref{cor:epsilon to hypervolume}.

Combining these results with the insights of \Cref{section:volume measures} quantifies the gap between the hypervolume indicator of a representation and the hypervolume indicator of the true nondominated set as a value that is controlled by the width alone.
\begin{corollary}
    \label{cor:width controlled interval}
    Let $B = \enc(L^\prime,U^\prime)$ satisfy \Cref{ass:initialization of B}, set $\uref := U^\prime$ and let $\Sigma(B)$ be as in \Cref{thm:width volume}.
    Let $\A \subseteq \mathcal{P} \cap \inner(B)$ be finite, nonempty and stable with a local upper bound set $U(\A)$, and let $L \subseteq L^\prime + K$ be nonempty and compact with $\nd \subseteq L + K$ and $\enc(L,U(\A)) \subseteq B$.
    Then, with $\varepsilon := w\big(\enc(L,U(\A))\big)$, it holds that
    \begin{equation}
        \label{eq:width controlled interval}
        H(\A,U^\prime) \leq H(\nd,U^\prime) \leq H(L,U^\prime), \qquad H(L,U^\prime) - H(\A,U^\prime) \leq \varepsilon \cdot \Sigma(B).
    \end{equation}
    In particular, $0 \leq H(\nd,U^\prime) - H(\A,U^\prime) \leq \varepsilon \cdot \Sigma(B)$.
\end{corollary}
\begin{proof}
    The two inequalities and the identity $H(L,U^\prime) - H(\A,U^\prime) = \delta_{vol}(\A,L)$ are those of \Cref{cor:certified hypervolume initial reference}.
    By \Cref{lem:certified interval enclosure}, $\delta_{vol}(\A,L) = \vol(\enc(L,U(\A)))$.
    The set $X := \enc(L,U(\A))$ is nonempty, since $\nd \subseteq L + K$ by assumption and $\nd \subseteq U(\A) - K$ by \Cref{lem:local upper bounds valid},
    it is order-convex by \Cref{lem:coverage order convex}, and $X \subseteq B$ by assumption, so \eqref{eq:width volume} gives $\vol(X) \leq w(X)\,\Sigma(B) = \varepsilon\,\Sigma(B)$, and hence \eqref{eq:width controlled interval}.
\end{proof}
For a reference set that is the upper bound set of the enclosure itself, no coupling through a local upper bound set is needed.
\begin{corollary}
    \label{cor:width controlled gap}
    Let $B$ satisfy \Cref{ass:initialization of B}, let $L,U \subseteq \R^m$ be nonempty and compact with $\nd \subseteq L + K$, $\nd \subseteq U - K$ and $\enc(L,U) \subseteq B$, and denote $\varepsilon := w(\enc(L,U))$.
    Then, with the reference set $\uref := U$, it holds that
    $\vol(\enc(L,U)) \leq \varepsilon \cdot \Sigma(B)$, and consequently $\operatorname{gap}(\A,L,U) \leq \varepsilon \cdot \Sigma(B)$ for every nonempty and compact $\A \subseteq \mathcal{P}$.
\end{corollary}
\begin{proof}
    The set $\enc(L,U)$ is nonempty because $\nd \subseteq \enc(L,U)$, it is order-convex and measurable by \Cref{lem:coverage order convex}, and it is contained in $B$ by assumption, so \eqref{eq:width volume} gives $\vol(\enc(L,U)) \leq w(\enc(L,U))\,\Sigma(B) = \varepsilon\,\Sigma(B)$.
    By \eqref{eq:hypervolume enclosure identity} this volume is $H(L,U)$, and $H(\A,U) \geq 0$, so \eqref{eq:certified gap} yields $\operatorname{gap}(\A,L,U) = H(L,U) - H(\A,U) \leq \varepsilon \cdot \Sigma(B)$.
\end{proof}

A further relation holds between the $\varepsilon$-indicator of a representation and its hypervolume deficit.
While closely related to the previous results, this relation requires neither finiteness nor stability of the representation.
The lower margin condition \eqref{eq:lower margin condition} below concerns the lower bounds of $B$, whereas the margin condition of \Cref{def:margin condition} concerns its upper bounds, and it keeps the admitted region $(\A - \varepsilon d) + K$ inside $L^\prime + K$.
For a box $B = [l^\prime,u^\prime]$, $K = \R^m_+$ and $d = e$, it reads $a - \varepsilon e \geq l^\prime$ for all $a \in \A$.
\begin{theorem}
    \label{thm:epsilon to hypervolume}
    Let $B = \enc(L^\prime,U^\prime)$ satisfy \Cref{ass:initialization of B} and set $\uref := U^\prime$.
    Let $\A \subseteq \mathcal{P}$ be nonempty and closed, let $\varepsilon \geq 0$ be such that $\A$ is an $\varepsilon$-approximation of $\nd$, and assume the lower margin condition
    \begin{equation}
        \label{eq:lower margin condition}
        \A - \varepsilon d \; \subseteq \; L^\prime + K.
    \end{equation}
    Then $\mathcal{C} := (\A + K,\ (\A - \varepsilon d) + K)$ is an attainable approximation certificate with $\mathcal{I} \subseteq \mathcal{O}$, and its coverage region $X$ satisfies
    \begin{equation*}
        0 \;\leq\; H(\nd,\uref) - H(\A,\uref) \;\leq\; \Lambda\big(X \cap (\uref - K)\big) \;\leq\; \varepsilon \cdot \Sigma(B).
    \end{equation*}
\end{theorem}
\begin{proof}
    Write $W := \uref - K$, $\mathcal{I} := \A + K$ and $\mathcal{O} := (\A - \varepsilon d) + K$.
    By \Cref{thm:paradigms}~(ii) the pair $\mathcal{C} = (\mathcal{I},\mathcal{O})$ is an attainable approximation certificate with $\mathcal{I} \subseteq \mathcal{O}$.

    The lower margin condition \eqref{eq:lower margin condition} yields $\mathcal{O} \subseteq L^\prime + K$, since $L^\prime + K$ is an upper set.
    Hence,
    \begin{equation*}
        X \cap W \;\subseteq\; \mathcal{O} \cap W \;\subseteq\; (L^\prime + K) \cap (U^\prime - K) \;=\; B,
    \end{equation*}
    and in particular $\Lambda(\mathcal{O} \cap W) \leq \Lambda(B) < \infty$ by \eqref{eq:compact intersection}, so all three hypervolume values below are finite.

    From $\mathcal{I} \subseteq \mathcal{P} \subseteq \mathcal{O}$ and monotonicity of $\Lambda$ we get
    $0 \leq H(\mathcal{P},\uref) - H(\mathcal{I},\uref) \leq H(\mathcal{O},\uref) - H(\mathcal{I},\uref)$, and the right-hand side equals $\Lambda(X \cap W)$ by \Cref{lem:volume identity}, whose two assumptions were just verified.
    Since $H(\A,\uref) = H(\mathcal{I},\uref)$ by \Cref{def:Hypervolume Indicator} and $H(\nd,\uref) = H(\mathcal{P},\uref)$ by \Cref{lem:external stability}, the left-hand side is the hypervolume deficit of $\A$.

    Finally $\mathcal{O} + \varepsilon d = \mathcal{I}$, so $\varepsilon$ is feasible in \Cref{def:directed gap} and $\delta_d(\mathcal{I} \mid \mathcal{O}) \leq \varepsilon$.
    Since $X \cap W \subseteq B$, we have $X \cap W \subseteq X \cap B$.
    Hence, \Cref{cor:gap to volume} then yields $\Lambda(X \cap W) \leq \vol(X \cap B) \leq \delta_d(\mathcal{I} \mid \mathcal{O}) \cdot \Sigma(B) \leq \varepsilon \cdot \Sigma(B)$.
\end{proof}
Due to the relation of an $\varepsilon$-approximation and the epsilon indicator from \Cref{lem:approximation indicator equivalence}, we can replace the tolerance $\varepsilon$ in \Cref{thm:epsilon to hypervolume} accordingly and obtain an alternative reading of that result.
\begin{corollary}
    \label{cor:epsilon to hypervolume}
    Let $B$ and $\uref := U^\prime$ be as in \Cref{thm:epsilon to hypervolume} and let $\A \subseteq \mathcal{P}$ be nonempty and compact with $\varepsilon^\ast := I_\varepsilon(\A,\nd)$.
    If $\A - \varepsilon^\ast d \subseteq L^\prime + K$, then
    \begin{equation*}
        0 \;\leq\; H(\nd,U^\prime) - H(\A,U^\prime) \;\leq\; I_\varepsilon(\A,\nd) \cdot \Sigma(B).
    \end{equation*}
\end{corollary}

No inequality holds in the opposite direction, and this is already the case for $m = 2$ and the natural ordering cone.
\begin{lemma}
    \label{lem:no reverse hypervolume bound}
    Let $K = \R^2_+$ with $d = e$.
    For every $D > 0$ and every $\eta > 0$ there exists an instance of \eqref{op:MOP} with $m = 2$, an area of interest $B$ as in \Cref{ass:initialization of B}, and a nonempty compact set $\A \subseteq \mathcal{P}$ satisfying the assumptions of \Cref{cor:epsilon to hypervolume}, such that
    \begin{equation*}
        H(\nd,U^\prime) - H(\A,U^\prime) \;\leq\; \eta \qquad \text{and} \qquad I_\varepsilon(\A,\nd) = D.
    \end{equation*}
    Thus, no bound of the hypervolume deficit from below by an increasing function of the $\varepsilon$-indicator exists.
\end{lemma}
\begin{proof}
    Let $\beta > 0$ arbitrary but fixed, and define $h := \max\{\tfrac{\beta}{2},\, \beta - \tfrac{\eta}{D}\}$, so that $0 < h < \beta$ and $D(\beta - h) \leq \eta$.
    Let $S := \{0,1\}$ with $f(0) := (0,0)$ and $f(1) := (-D,h)$.
    The two image points are componentwise incomparable, so $\nd = \{(0,0),(-D,h)\}$.
    Choose $L^\prime := \{(-D-1,-D-1)\}$ and $U^\prime := \{(\beta,\beta)\}$, so that $B = [-D-1,\beta]^2$ and $\nd \subseteq \inner(B)$.
    Finally, define $\A := \{(0,0)\}$, which is compact and contained in $\mathcal{P}$.

    Covering $(-D,h)$ from $\A$ requires $(0,0) \leq (-D+\varepsilon,\,h+\varepsilon)$, hence $\varepsilon \geq D$, while covering $(0,0)$ requires only $\varepsilon \geq 0$, so $I_\varepsilon(\A,\nd) = D$.
    The lower margin condition holds, since $\A - D e = \{(-D,-D)\} \subseteq L^\prime + \R^2_+$.
    For the difference of hypervolume indicators, we have that
    \begin{equation*}
        (\A + \R^2_+) \cap (U^\prime - \R^2_+) = [0,\beta]^2, \quad
        (\nd + \R^2_+) \cap (U^\prime - \R^2_+) = [0,\beta]^2 \cup \big([-D,\beta] \times [h,\beta]\big),
    \end{equation*}
    which differ by $\set{y \in \R^2}{-D \leq y_1 < 0,\ h \leq y_2 \leq \beta}$ of measure $D(\beta - h) \leq \eta$.
\end{proof}

Finally, it is important to mention that the results reported in this section do not yield an equivalence between the two families of measures, since the volume of a coverage is not controlled by its width.

\pagebreak
\begin{theorem}
    \label{thm:no collapse}
    Let $B$ satisfy \Cref{ass:initialization of B}. Then the following holds:
    \begin{enumerate}
        \item Every nonempty measurable and order-convex set $X \subseteq B$ satisfies
              \begin{equation*}
                  \frac{\vol(X)}{\Sigma(B)} \;\leq\; w(X) \;\leq\; \Big( \frac{\vol(X)}{\theta} \Big)^{1/m}.
              \end{equation*}
        \item If $B$ contains an order interval $[l,l+cd]$ with $c > 0$, then for every $t \in (0,c)$ there are nonempty compact and order-convex sets $X_1, X_2 \subseteq B$ with $w(X_1) = w(X_2) = t$ and
              \begin{equation*}
                  \frac{\vol(X_1)}{\vol(X_2)} \;\geq\; m \left( \frac{c-t}{t} \right)^{m-1},
              \end{equation*}
              which tends to $\infty$ as $t$ tends to $0$.
    \end{enumerate}
\end{theorem}
\begin{proof}
    Statement (i) is \eqref{eq:width volume} rearranged.
    To prove (ii), let $u := l + cd$, $X_2 := [l,l+td]$ and $X_1 := [l,u] \setminus \inner([l,u]+td)$, which is compact.
    The set $X_1$ is order-convex, since for $a \leq_K y \leq_K b$ with $a,b \in X_1$ order-convexity of $[l,u]$ gives $y \in [l,u]$, while $y \in \inner([l,u]+td)$ would read $l+td <_K y <_K u+td$ and together with $y \leq_K b \leq_K u <_K u+td$ would give $l+td <_K b <_K u+td$, contradicting $b \in X_1$.
    Moreover $w(X_1) = t$, since $l$ and $l+td$ lie in $[l,u]$ by $t < c = \sigma(l,u)$ and in $X_1$ because neither $l+td <_K l$ nor $l+td <_K l+td$ holds, while $z,z+t^\prime d \in X_1$ with $t^\prime > t$ would give $l+td <_K z + t^\prime d \leq_K u <_K u+td$ and hence $z + t^\prime d \notin X_1$.
    The order interval $X_2$ is compact and order-convex as well, with $w(X_2) = \sigma(l,l+td) = t$ and $\vol(X_2) = t^m \theta$.
    Since $[l,u] \cap ([l,u]+td) = [l+td,u]$ and the boundary of an order interval is a null set by \Cref{lem:null boundary}, the volume of $X_1$ is $\vol([l,u]) - \vol([l+td,u]) = \theta\,(c^m - (c-t)^m)$.
    Finally $c^m - (c-t)^m = \int_{c-t}^{c} m s^{m-1}\,\mathrm{d}s \geq t \, m (c-t)^{m-1}$, and dividing by $t^m$ provides the inequality in (ii).
\end{proof}
Two regions of the same width can therefore have volumes whose quotient is arbitrarily large, see \Cref{fig:gap volume}.
For this reason, the generalized theory on quality measures of approximation certificates carries both a gap-type and a volume-type family.
Moreover, a gap-type and a volume-type measure can rank two certificates in opposite order.
Such contradicting quality measures are well known for heuristic methods, see \citep{SiweiJiang2014,Zitzler2003}.
Within our framework, they can only occur for certificates that are incomparable with respect to the refinement order, since all measures involved are refinement-monotone, see \Cref{thm:monotonicity directed gap,thm:monotonicity volume}.

\Cref{tab:conversion,tab:conversion families} in the appendix collect the conversions proved in this paper within each of the two families of measures and between them, summarized in words in the first column, together with the assumptions each of them needs beyond the standing assumptions on \eqref{op:MOP}.
The conversions that do not hold in general, i.e., where counterexamples are available, are listed in \Cref{tab:non-conversion}.


\FloatBarrier
\section{Conclusions}
\label{section:conclusions}
An approximation of the nondominated set of \eqref{op:MOP} typically excludes one region of the criterion space and/or admits another.
We introduced the formal concept of approximation certificates to describe that pair and have shown that a variety of methods from the literature produce exactly such certificates.
What is more, we have shown that the quality measures associated to these methods are functionals of the corresponding approximation certificates and are special instances of the general gap-type and volume-type measures of \Cref{section:gap measures,section:volume measures}.
They are monotone along the order in which one approximation certificate refines another, and in addition allow to compare approximation certificates that are not refinements of each other.
The gap-type and the volume-type measures convert into each other at the constants of \Cref{tab:conversion families}, but for certain pairs no such conversion exists, see \Cref{tab:non-conversion}.

The unified framework of approximation certificates and their quality measures is a first step towards comparability of different approximation paradigms, bridging the gap between previously mostly separated streams of literature.
In fact, our theory makes it possible to compare and to mutually enhance different approximation paradigms, e.g., by using the lower bound set of an enclosure to provide an upper bound on the gap between the hypervolume indicator of a given approximation and the true nondominated set.
Our theory thus shows that the existing quality measures, which can be compared within the presented framework, already allow one to evaluate and compare approximations of the nondominated set.
For this reason, the focus should be on using these measures to their full potential before developing new quality measures tailored to specific algorithms.

Finally, we want to point out two directions for future research that will further strengthen the understanding of general approximation certificates.
The first one is quality comparison of approximation certificates that are incomparable with respect to the refinement order.
This is closely related to the compatibility and completeness question discussed in \citep{Zitzler2003} for representations and needs a proper generalized theory.
The second one is to gain a better understanding of the behavior of gap-type and volume-type measures under various approximation scenarios.
In particular, comparing gap-type and volume-type measures before and after an iteration of an approximation algorithm might lead to a better understanding of what such a single iteration actually contributes.
Due to the nature of gap-type measures essentially quantifying worst-case improvement, this might make it possible to characterize the ``minimal'' approximation needed to guarantee a certain quality, e.g., how many points are needed for generators of local upper and local lower bound sets of an enclosure to guarantee a certain width.

\bibliographystyle{siam}
\bibliography{literature}

\newpage
\appendix
\section{Appendix}
\label{section:Appendix}
This appendix complements the main text in three respects.
First, it shows that the constant $\Sigma(B)$ of \Cref{cor:width controlled interval} is sharp.
Second, it discusses quality measures from the literature that lie outside the framework of approximation certificates and that appear at the end of \Cref{section:certificates}.
Third, \Cref{tab:conversion,tab:conversion families,tab:non-conversion} at the end of the appendix summarize the conversions between quality measures proven in this paper and the conversions that do not hold in general.

The following example shows that no constant smaller than $\Sigma(B)$ is in general admissible in \eqref{eq:width controlled interval}.
\begin{example}
    \label{ex:width controlled interval sharp}
    Let $K = \R^m_+$ with $d = e$, $c > 0$, $\eta > 0$, and $\varepsilon \in (0,c)$.
    Take $S := \{0,1\}$ with $f(0) := 0$ and $f(1) := \varepsilon e$, so that $\nd = \{0\}$, and put $L^\prime := \{-\eta e\}$ and $U^\prime := \{c e\}$, hence $B = [-\eta,c]^m$ and $\nd \subseteq \inner(B)$.
    For $\A := \{\varepsilon e\}$ and $L := \{0\}$, the set $U(\A) := \set{u^i}{i \in [m]}$ with $u^i_i := \varepsilon$ and $u^i_j := c$ for $j \neq i$ is a local upper bound set given $\A$, and
    \begin{equation*}
        \enc(L,U(\A)) = \set{y \in [0,c]^m}{\min_{i \in [m]} y_i \leq \varepsilon}
    \end{equation*}
    has width $\varepsilon$ and volume $c^m - (c-\varepsilon)^m$.
    From $H(\nd,U^\prime) = c^m$ and $H(\A,U^\prime) = (c-\varepsilon)^m$ we obtain the difference $c^m - (c-\varepsilon)^m$, while the bound of \Cref{cor:width controlled interval} is $\varepsilon \cdot \Sigma(B) = \varepsilon \cdot m (c+\eta)^{m-1}$.
    The quotient of the two tends to $1$ as $\varepsilon$ and $\eta$ tend to zero.
\end{example}

Beyond quality measures based on the directed gap, there is a second line of research that measures the quality of an approximation metrically by its distance to a reference set.
The following goes back to Say{\i}n \citep{Sayin2000}.
\begin{definition}
    \label{def:coverage error}
    Let $\A \subseteq \R^m$ be a nonempty approximation of the nondominated set $\nd$ of \eqref{op:MOP}, let $R \subseteq \R^m$ be a nonempty reference set, and let $\mathrm{dist} \colon \R^m \times \R^m \to \R_+$ be a metric on $\R^m$.
    Then $\A$ is called a $\mathrm{dist}_\varepsilon$-representation of $R$ for some $\varepsilon \geq 0$ if for all $r \in R$ there exists some $a \in \A$ with $\mathrm{dist}(r,a) \leq \varepsilon$.
    The smallest value of $\varepsilon \geq 0$ that meets this definition, that is
    \begin{equation*}
        c_\varepsilon(\A,R) := \inf \set{\varepsilon \geq 0}{\forall r \in R \; \exists a \in \A \colon \mathrm{dist}(r,a) \leq \varepsilon},
    \end{equation*}
    is called coverage error of the $\mathrm{dist}_\varepsilon$-representation.
\end{definition}
In the original definition of \citep{Sayin2000} only discrete sets $\A \subseteq R$ are considered, which we relaxed here for our setting.
We remark that the coverage error does not involve the ordering cone, and for this reason it falls outside the framework of \Cref{section:certificates}.
Using the Chebyshev norm, the $\varepsilon$-indicator can be interpreted as the one-sided version of the coverage error, at a constant depending on $d \in \inner(K)$.
\begin{lemma}
    \label{lem:indicator coverage chain}
    Let $\A, R \subseteq \R^m$ be nonempty.
    Write $c_\varepsilon^\infty(\A,R)$ for the coverage error with respect to the metric $\mathrm{dist}_\infty(x,y) := \norm{y-x}_\infty$, and $c_\varepsilon^{\norm{\cdot}}(\A,R)$ for the coverage error with respect to $\mathrm{dist}(x,y) := \norm{y-x}$ for an arbitrary norm $\norm{\cdot}$ on $\R^m$.
    Then, with the finite constant $C_{\norm{\cdot}} := \sup_{x \neq 0} \norm{x}_\infty / \norm{x}$ and with
    \begin{equation}
        \label{eq:cone inradius}
        \rho_K(d) \; := \; \max \set{r \geq 0}{d + \ball_r \subseteq K} \; > \; 0,
    \end{equation}
    it holds that
    \begin{equation*}
        \rho_K(d) \, I_\varepsilon(\A,R) \; \leq \; c_\varepsilon^\infty(\A,R) \; \leq \; C_{\norm{\cdot}} \, c_\varepsilon^{\norm{\cdot}}(\A,R).
    \end{equation*}
    For every norm with $\norm{\cdot}_\infty \leq \norm{\cdot}$ pointwise, for instance the Euclidean norm, the second inequality holds with $C_{\norm{\cdot}} = 1$, and in the default case $K = \R^m_+$ with $d = e$ the first one holds with $\rho_K(d) = 1$.
\end{lemma}
\begin{proof}
    The value $\rho_K(d)$ is positive because $d \in \inner(K)$, and the maximum is attained because $K$ is closed.
    For the first inequality let $\varepsilon \geq 0$ be feasible for the condition defining $c_\varepsilon^\infty(\A,R)$ and let $r \in R$, so that there exists $z \in \A$ with $\norm{z - r}_\infty \leq \varepsilon$.
    For $\varepsilon = 0$ this gives $z = r$ and hence $z \leq_K r$, so assume $\varepsilon > 0$.
    Setting $\varepsilon^\prime := \varepsilon / \rho_K(d) > 0$ we obtain
    \begin{equation*}
        r + \varepsilon^\prime d - z \; \in \; \varepsilon^\prime d + \ball_{\varepsilon} \; = \; \varepsilon^\prime \big( d + \ball_{\rho_K(d)} \big) \; \subseteq \; \varepsilon^\prime K \; = \; K,
    \end{equation*}
    that is $z \leq_K r + \varepsilon^\prime d$, so $\varepsilon^\prime$ is feasible in \Cref{def:epsilon indicator} and $\rho_K(d)\,I_\varepsilon(\A,R) \leq \varepsilon$.
    For the second inequality note that $\norm{x}_\infty \leq C_{\norm{\cdot}} \norm{x}$ for all $x \in \R^m$, with $C_{\norm{\cdot}}$ finite by the equivalence of norms on $\R^m$, so that a tolerance $\varepsilon$ feasible for $c_\varepsilon^{\norm{\cdot}}$ makes $C_{\norm{\cdot}}\,\varepsilon$ feasible for $c_\varepsilon^\infty$.
\end{proof}
The coverage error also penalizes deviations in the directions in which the approximation is better than the reference set, which $\varepsilon$-dominance with respect to $K$ deliberately ignores, so a reverse inequality is not to be expected.
\begin{example}
    \label{ex:indicator blind to spread}
    Let $K = \R^2_+$ with $d = e$, let $R = \{(0,1),(1,0)\}$, and let $\A = \{(\mu,0)\}$ for $\mu \in (0,1]$.
    Then $I_\varepsilon(\A,R) = \mu$, since the point $(\mu,0)$ additively $\mu$-dominates both reference points, while $c_\varepsilon^\infty(\A,R) = 1$ regardless of $\mu$, driven by the reference point $(0,1)$.
    The quotient $c_\varepsilon^\infty(\A,R)/I_\varepsilon(\A,R) = 1/\mu$ is unbounded.
\end{example}
A single point can therefore $\varepsilon$-dominate the nondominated set without covering it metrically, which is the common criticism that the $\varepsilon$-indicator does not measure the spread of an approximation.

The coverage error is the first of a family of measures that the framework of \Cref{section:certificates} does not cover.
This family further includes the uniformity level of Say{\i}n \citep{Sayin2000}, the overall Pareto spread of Wu and Azarm \citep{Wu2001}, as well as the inverted generational distance and the averaged Hausdorff distance of Sch\"utze et al.\ \citep{Schuetze2012}.
Each of these measures is a function of a point set, and it becomes a function of a certificate by the observation that a nonempty stable generator $\A$ is the set of $\leq_K$-minimal points of $\mathcal{I} = \A + K$, so every function of $\A$ is a quality measure on the class of certificates whose excluded region is generated by a nonempty stable set.
However, these measures are in general not refinement-monotone.
\begin{example}
    \label{ex:boundary}
    Let $K = \R^2_+$ with $d = e$ and let $S := \{0,1,2\}$ with $f(0) := (0,0)$, $f(1) := (-10,1)$ and $f(2) := (-11,2)$, so that $\nd = \{(0,0),(-10,1),(-11,2)\}$, and let $L^\prime := \{(-12,-1)\}$ and $U^\prime := \{(1,3)\}$, so that $B = [-12,1] \times [-1,3]$ satisfies \Cref{ass:initialization of B}.
    Put $\mathcal{O} := L^\prime + \R^2_+$ and let $\mathcal{C}_j := (\A_j + \R^2_+, \mathcal{O})$, $j = 1,2$, be the representation certificates of \Cref{thm:paradigms}~(i) for
    \begin{equation*}
        \A_1 := \{(-10,1),\,(-11,2)\}, \qquad \A_2 := \{(0,1),\,(-9,2)\}.
    \end{equation*}
    Then both $\A_j$ are stable, both $\mathcal{C}_j$ are attainable, and $\mathcal{C}_1 \preceq \mathcal{C}_2$ holds while $\mathcal{C}_2 \preceq \mathcal{C}_1$ does not.
    However, the following quality measures are not refinement-monotone on the attainable certificates:
    \begin{enumerate}
        \item The coverage error of \Cref{def:coverage error} with respect to $\mathrm{dist}_\infty$, which here coincides with the Hausdorff distance of $\A_j$ and $\nd$ with respect to $\mathrm{dist}_\infty$ and which is to be minimized:
              $c_\varepsilon^\infty(\A_1,\nd) = 10 > 2 = c_\varepsilon^\infty(\A_2,\nd)$.
        \item Say{\i}n's uniformity level $\delta(\A) := \min \set{\mathrm{dist}(a,a^\prime)}{a,a^\prime \in \A,\ a \neq a^\prime}$ of \citep[Definition~4]{Sayin2000}, which is to be maximized:
              $-\delta(\A_1) = -1 > -9 = -\delta(\A_2)$ for $\mathrm{dist} = \mathrm{dist}_\infty$, and $-\sqrt2 > -\sqrt{82}$ for the Euclidean norm.
        \item The overall Pareto spread of Wu and Azarm \citep[Section~3.2.1]{Wu2001}, i.e., the ratio
              \begin{equation*}
                  \mathrm{OPS}(\A) := \prod_{k \in [m]} \encbs{\max_{a \in \A} a_k - \min_{a \in \A} a_k} \Big/ \prod_{k \in [m]} \encbs{p^{\mathrm{b}}_k - p^{\mathrm{g}}_k}
              \end{equation*}
              of the volume of the box spanned by $\A$ to the volume of the box spanned by the good point $p^{\mathrm{g}}$ and the bad point $p^{\mathrm{b}}$ of \citep{Wu2001}, taken here as the componentwise minimum and the componentwise maximum of $\nd$, which their definition admits, and which is to be maximized:
              $-\mathrm{OPS}(\A_1) = -1/22 > -9/22 = -\mathrm{OPS}(\A_2)$.
        \item The inverted generational distance $\mathrm{IGD}_p(\A,\nd) := \big(\tfrac{1}{\encbs{\nd}}\sum_{r \in \nd} \min_{a \in \A} \mathrm{dist}(a,r)^p\big)^{1/p}$, which is to be minimized:
              $\mathrm{IGD}_1(\A_1,\nd) = 10/3 > 4/3 = \mathrm{IGD}_1(\A_2,\nd)$ for $\mathrm{dist} = \mathrm{dist}_\infty$.
        \item The averaged Hausdorff distance $\Delta_p := \max\{\mathrm{GD}_p,\mathrm{IGD}_p\}$ of Sch\"utze et al.\ \citep{Schuetze2012}, where $\mathrm{GD}_p(\A,\nd) := \big(\tfrac{1}{\encbs{\A}}\sum_{a \in \A} \min_{r \in \nd} \mathrm{dist}(a,r)^p\big)^{1/p}$:
              $\Delta_1(\A_1,\nd) = 10/3 > 4/3 = \Delta_1(\A_2,\nd)$ for $\mathrm{dist} = \mathrm{dist}_\infty$.
    \end{enumerate}
\end{example}

\clearpage
\begin{table}[tbp]
    \centering
    \footnotesize
    \setlength{\tabcolsep}{4pt}
    \renewcommand{\arraystretch}{1.15}
    \begin{tabular}{@{}>{\raggedright\arraybackslash}p{4.5cm}>{\raggedright\arraybackslash}p{6.0cm}>{\raggedright\arraybackslash}p{4.3cm}@{}}
        \toprule
        Statement & Conversion                                                                                                                             & Additional assumptions \\
        \midrule
        \multicolumn{3}{@{}l}{\bfseries Gap-type measures among each other}                                                                                                         \\
        \convsep
        The $\varepsilon$-indicator of a representation bounds the width of the enclosure it induces (\Cref{lem:representation to enclosure} and \Cref{thm:width bounds epsilon indicator chain})
                  & $w\big(\enc(\A - \varepsilon^\ast d,\, U(\A))\big) \leq \varepsilon^\ast := I_\varepsilon(\A,\nd)$
                  & $\A \subseteq \mathcal{P} \cap \inner(B)$ finite and stable                                                                                                     \\
        \convsep
        The width of an enclosure around a representation bounds its $\varepsilon$-indicator (\Cref{thm:width bounds epsilon indicator})
                  & $I_\varepsilon(\A,\nd) \leq w\big(\enc(L,U(\A))\big)$
                  & as above, $L \subseteq L^\prime + K$ a lower bound set, margin condition of \Cref{def:margin condition}                                                         \\
        \convsep
        $\varepsilon$-indicators along two directions $a$ and $b$ bound each other up to the cone constant (\Cref{cor:direction constants}~(ii))
                  & $\hat I^a(\A,R) \leq \kappa_K(a \mid b)\,\hat I^b(\A,R)$
                  & \textemdash                                                                                                                                                     \\
        \convsep
        Directed gaps along two directions $a$ and $b$ bound each other up to the cone constant (\Cref{lem:cone constant})
                  & $\delta_a(\mathcal{I} \mid \mathcal{O}) \leq \kappa_K(a \mid b)\,\delta_b(\mathcal{I} \mid \mathcal{O})$
                  & $\mathcal{I}$ an upper set                                                                                                                                      \\
        \convsep
        Replacing a representation by its convex hull does not increase the directed gap (\Cref{lem:convexification bound})
                  & $\delta_d\big(\conv(\A)+K \mid L+K\big) \leq \delta_d(\A+K \mid L+K)$
                  & $\mathcal{P}$ convex, $\A$ and $L$ compact                                                                                                                      \\
        \convsep
        The convex hull of an $\varepsilon$-approximation keeps the directed gap below $\varepsilon$ (\Cref{cor:guarantee convexifies})
                  & $\delta_d\big(\conv(\A)+K \mid (\A - \varepsilon d)+K\big) \leq \varepsilon$
                  & $\mathcal{P}$ convex, $\A$ compact, stable and an $\varepsilon$-approximation                                                                                   \\
        \convsep
        The coverage error in the maximum norm bounds the $\varepsilon$-indicator (\Cref{lem:indicator coverage chain})
                  & $I_\varepsilon(\A,R) \leq c_\varepsilon^\infty(\A,R) / \rho_K(d)$
                  & \textemdash                                                                                                                                                     \\
        \midrule
        \multicolumn{3}{@{}l}{\bfseries Volume-type measures among each other}                                                                                                      \\
        \convsep
        The hypervolume of a lower bound set, with an upper bound set as reference, is the volume of their enclosure (\Cref{eq:hypervolume enclosure identity})
                  & $H(L,U) = \vol\big(\enc(L,U)\big)$
                  & $L,U$ compact bound sets                                                                                                                                        \\
        \convsep
        The hypervolume gap between a lower bound set and a representation is their difference volume and the volume of the enclosure they induce (\Cref{cor:certified hypervolume initial reference} and \Cref{lem:certified interval enclosure})
                  & $H(L,U^\prime)-H(\A,U^\prime) = \delta_{vol}(\A,L)$ \newline \hspace*{2em}$= \vol\big(\enc(L,U(\A))\big)$
                  & $\A \subseteq \mathcal{P} \cap \inner(B)$ finite and stable, $L \subseteq L^\prime + K$ a lower bound set, $\enc(L,U(\A)) \subseteq B$                          \\
        \bottomrule
    \end{tabular}
    \caption{Conversions between quality measures of the same family proven in this paper, each of which holds under the listed assumptions in addition to the standing assumptions, with the notation of \Cref{tab:notation}}
    \label{tab:conversion}
\end{table}

\begin{table}[tbp]
    \centering
    \footnotesize
    \setlength{\tabcolsep}{4pt}
    \renewcommand{\arraystretch}{1.15}
    \begin{tabular}{@{}>{\raggedright\arraybackslash}p{4.5cm}>{\raggedright\arraybackslash}p{6.0cm}>{\raggedright\arraybackslash}p{4.3cm}@{}}
        \toprule
        Statement & Conversion                                                                                                                                 & Additional assumptions \\
        \midrule
        \multicolumn{3}{@{}l}{\bfseries Width and volume of a region}                                                                                                                   \\
        \convsep
        The width of a region in $B$ bounds its volume (\Cref{thm:width volume})
                  & $\vol(X) \leq w(X)\,\Sigma(B)$
                  & $X \subseteq B$ measurable                                                                                                                                          \\
        \convsep
        The volume of an order-convex region bounds its width (\Cref{thm:width volume})
                  & $\theta \, w(X)^m \leq \vol(X)$
                  & $X$ measurable and order-convex                                                                                                                                     \\
        \midrule
        \multicolumn{3}{@{}l}{\bfseries Gap-type measures bound volume-type measures}                                                                                                   \\
        \convsep
        The directed gap of a certificate, along any direction $b$, bounds the volume of its coverage region (\Cref{cor:gap to volume})
                  & $\vol(X \cap B) \leq \kappa_K(d \mid b)\,\delta_b(\mathcal{I} \mid \mathcal{O})\,\Sigma(B)$
                  & $\mathcal{I} \subseteq \mathcal{O}$                                                                                                                                 \\
        \convsep
        The width of the enclosure around a representation bounds its hypervolume gap to the lower bound set (\Cref{cor:width controlled interval})
                  & $H(\A,U^\prime) \leq H(\nd,U^\prime) \leq H(L,U^\prime)$, \newline $H(L,U^\prime)-H(\A,U^\prime) \leq w\big(\enc(L,U(\A))\big)\,\Sigma(B)$
                  & $\A \subseteq \mathcal{P} \cap \inner(B)$ finite and stable, $L \subseteq L^\prime + K$ a lower bound set, $\enc(L,U(\A)) \subseteq B$                              \\
        \convsep
        The width of an enclosure bounds the hypervolume gap of every representation, with the upper bound set $U$ as reference (\Cref{cor:width controlled gap})
                  & $H(L,U)-H(\A,U) \leq w\big(\enc(L,U)\big)\,\Sigma(B)$
                  & $L,U$ compact bound sets, $\enc(L,U) \subseteq B$, $\A \subseteq \mathcal{P}$ compact                                                                               \\
        \convsep
        The $\varepsilon$-indicator of a representation bounds its hypervolume deficit (\Cref{cor:epsilon to hypervolume})
                  & $0 \leq H(\nd,U^\prime)-H(\A,U^\prime) \leq I_\varepsilon(\A,\nd)\,\Sigma(B)$
                  & $\A \subseteq \mathcal{P}$ compact, lower margin condition \eqref{eq:lower margin condition}                                                                        \\
        \bottomrule
    \end{tabular}
    \caption{Conversions between gap-type and volume-type measures proven in this paper, each of which holds under the listed assumptions in addition to the standing assumptions, with the notation of \Cref{tab:notation}}
    \label{tab:conversion families}
\end{table}

\begin{table}[tbp]
    \centering
    \footnotesize
    \setlength{\tabcolsep}{4pt}
    \renewcommand{\arraystretch}{1.15}
    \begin{tabular}{@{}>{\raggedright\arraybackslash}p{4.5cm}>{\raggedright\arraybackslash}p{6.0cm}>{\raggedright\arraybackslash}p{4.3cm}@{}}
        \toprule
        Statement & Non-conversion                                                                                       & Assumptions of the counterexample \\
        \midrule
        Even an exact representation can induce, through its local bound sets, an enclosure of arbitrarily large width (\Cref{ex:associated width bad})
                  & $\not \exists \gamma > 0 \colon w\big(\enc(L(\A),U(\A))\big) \leq \gamma \, I_\varepsilon(\A,\nd)$
                  & $K = \R^2_+$, $\A = \nd$ finite, margin condition                                                                                        \\
        \convsep
        Regions of the same width can have arbitrarily different volumes, so the lower bound $\theta\,w(X)^m$ on the volume cannot be reversed (\Cref{thm:no collapse}~(ii))
                  & $\not \exists \gamma > 0 \colon \vol(X) \leq \gamma \, w(X)^m$
                  & $X \subseteq B$ compact and order-convex                                                                                                 \\
        \convsep
        A small hypervolume deficit does not imply a small $\varepsilon$-indicator, so the bound of \Cref{cor:epsilon to hypervolume} cannot be reversed (\Cref{lem:no reverse hypervolume bound})
                  & $\not \exists \gamma > 0 \colon \gamma \, I_\varepsilon(\A,\nd) \leq H(\nd,U^\prime)-H(\A,U^\prime)$
                  & $K = \R^2_+$, $\A \subseteq \mathcal{P}$ compact, lower margin condition                                                                 \\
        \convsep
        A small $\varepsilon$-indicator does not imply a small coverage error, since a single point can $\varepsilon$-dominate a set without covering it (\Cref{ex:indicator blind to spread})
                  & $\not \exists \gamma > 0 \colon c_\varepsilon^\infty(\A,R) \leq \gamma \,I_\varepsilon(\A,R)$
                  & $K = \R^2_+$                                                                                                                             \\
        \bottomrule
    \end{tabular}
    \caption{Conversions between quality measures that do not hold in general, each shown by a counterexample, with the notation of \Cref{tab:notation}}
    \label{tab:non-conversion}
\end{table}

\begin{table}[tbp]
    \centering
    \footnotesize
    \setlength{\tabcolsep}{4pt}
    \renewcommand{\arraystretch}{1.15}
    \begin{tabular}{@{}>{\raggedleft\arraybackslash}p{1.6cm}>{\raggedright\arraybackslash}p{5.7cm}>{\raggedleft\arraybackslash}p{1.7cm}>{\raggedright\arraybackslash}p{5.5cm}@{}}
        \toprule
        $\nd$                       & nondominated set                               & $w$                                 & width                                                                                  \\
        $\mathcal{P}$               & upper image $f(S) + K$                         & $\vol$                              & volume                                                                                 \\
        $B$                         & area of interest $\enc(L^\prime,U^\prime)$     & $I_\varepsilon$                     & additive $\varepsilon$-indicator                                                       \\
        $\A$                        & representation                                 & $\hat I^a$                          & $\max\{I_\varepsilon^a,0\}$ for a direction $a$                                        \\
        $R$                         & reference set                                  & $\delta_a$                          & directed gap along $a$                                                                 \\
        $L$                         & lower bound set                                & $\delta_{vol}$                      & difference volume                                                                      \\
        $L(\A)$, $U(\A)$            & local lower and upper bound sets given $\A$    & $\kappa_K(a \mid b)$                & cone constant of \Cref{lem:cone constant}                                              \\
        $\enc(L,U)$                 & enclosure given $L$ and $U$                    & $H(\cdot,U^\prime)$                 & hypervolume indicator with reference set $U^\prime$                                    \\
        $(\mathcal{I},\mathcal{O})$ & approximation certificate                      & $\Sigma(B)$, $\theta$               & shadow of $B$ and volume of $[0,d]$, see \Cref{thm:width volume}                       \\
        $X$                         & coverage region of $(\mathcal{I},\mathcal{O})$ & $c_\varepsilon^\infty$, $\rho_K(d)$ & coverage error in the maximum norm and constant of \Cref{lem:indicator coverage chain} \\
        \bottomrule
    \end{tabular}
    \par\smallskip
    \begin{minipage}{15.3cm}
        All sets are nonempty and $a,b \in \inner(K)$.
        In the default case $K = \R^m_+$ and $d = e$ it holds that $\theta = \rho_K(d) = 1$, $\kappa_K(a \mid b) = \max_{i \in [m]} b_i/a_i$, and $\Sigma(B) = m c^{m-1}$ for a cube $B$ of edge length $c$.
    \end{minipage}
    \caption{Notation used in this paper and in \Cref{tab:conversion,tab:conversion families,tab:non-conversion}}
    \label{tab:notation}
\end{table}

\end{document}